\documentclass[10pt,letterpaper]{article}
\usepackage[margin=1.05in]{geometry}
\usepackage{amsmath,amssymb,amsthm,xcolor,graphicx,booktabs}
\usepackage[authoryear,round]{natbib}
\newtheorem{theorem}{Theorem}[section]
\newtheorem{lemma}[theorem]{Lemma}
\newtheorem{corollary}[theorem]{Corollary}
\newcommand{\newsiamthm}[2]{\newtheorem{#1}[theorem]{#2}}
\DeclareRobustCommand{\email}[1]{\texttt{#1}}
\newenvironment{keywords}{\par\smallskip\noindent\small\textbf{Key words.} }{\par\smallskip}
\newenvironment{MSCcodes}{\par\noindent\small\textbf{MSC codes.} }{\par\smallskip}
\numberwithin{equation}{section}
\numberwithin{table}{section}
\numberwithin{figure}{section}
\makeatletter
\renewcommand{\@fnsymbol}[1]{\ensuremath{\ifcase#1\or *\or\dagger\or\ddagger\else\@arabic{#1}\fi}}
\makeatother
\date{}

\usepackage{hyperref}
\newif\ifmarked\markedfalse

\newsiamthm{assumption}{Assumption}
\newcommand{\n}[1]{\lVert #1\rVert_{H'}}
\newcommand{\ip}[2]{(#1,#2)_{H'}}
\newcommand{\R}{\mathbb R}
\newcommand{\N}[1]{\lVert #1\rVert}
\newcommand{\rb}{\bar\rho}
\newcommand{\dist}{\operatorname{dist}}
\newcommand{\diag}{\operatorname{diag}}
\newcommand{\Acc}{\operatorname{Acc}}
\newcommand{\T}{\mathbb T}
\newcommand{\dd}{\,\mathrm{d}}
\newcommand{\ee}{\varepsilon}
\newcommand{\IQ}{\mathbb Q}
\hypersetup{hidelinks,pdfauthor={Leo G. Rebholz and Fei Xue},pdftitle={Asymptotic convergence of nonlinear GMRES: sharp rates and irregular residual behavior}}
\title{{\color{black}Asymptotic convergence of nonlinear GMRES: sharp rates and irregular residual behavior}%
\thanks{\textbf{Funding.} Leo G. Rebholz was partially supported by Department of Energy grant DE-SC0025292. Fei Xue was partially supported by National Science Foundation grant DMS-2608905.}}
\author{Leo G. Rebholz\thanks{School of Mathematical and Statistical Sciences, Clemson University, Clemson, SC 29634, USA
(\email{rebholz@clemson.edu}, \email{fxue@clemson.edu}).}
\and Fei Xue\footnotemark[2]}

\begin{document}
\setlength{\textfloatsep}{10pt plus 2pt minus 2pt}
\setlength{\intextsep}{9pt plus 2pt minus 2pt}
\setlength{\floatsep}{8pt plus 2pt minus 2pt}
\maketitle

\begin{abstract}
{\color{black} To address the open problem of characterizing the asymptotic convergence of extrapolation methods, we study nonlinear GMRES near a solution and show that its long-term convergence can be considerably more subtle than its step-by-step residual minimization suggests. Under local smoothness and coercivity assumptions, we establish a sharp uniform local convergence rate in finite dimensions and connect it to the linearized residual iteration. For normal linearizations, residual reduction factors converge along every sufficiently small nonterminating orbit, whereas nonnormality can lead to more complicated behavior. Through explicit examples, we show that finite convergence histories can obscure a substantial change in the worst-case asymptotic rate. We also construct a smooth problem for which the asymptotic behavior depends sensitively on the initial residual direction: even with a locally contractive underlying iteration, the root convergence factor need not exist. This can occur despite the existence of a common limiting distribution of residual reduction factors. These phenomena already arise at depth one, a minimal setting that also has a natural interpretation as adaptive relaxation: each step chooses a relaxation parameter by minimizing an affine model of the residual.}

\end{abstract}

\section{Introduction}

{\color{black} Extrapolation methods can accelerate nonlinear solvers by combining information from iterates. Their coefficients are chosen to improve a local residual model, but the relationship between this step-by-step optimization and long-term convergence can be subtle. In particular, residual reductions observed in a finite computation need not reveal the asymptotic convergence rate. We investigate these questions for nonlinear GMRES, establishing sharp local convergence results and constructing examples that reveal how transient behavior and long-term rates can differ.}

Let $H$ be a real Hilbert space with dual $H'$ equipped with its induced norm. To solve $g(x)=0$ for $g:H\to H'$, suppose we have a fixed point map $q:H\to H$ with $q(x^*)=x^*$ at a root $x^*$. Nonlinear GMRES (NGMRES), introduced by Washio and Oosterlee \citeyearpar{wo97} and Oosterlee and Washio \citeyearpar{ow00}, can accelerate a convergent iteration and sometimes make a divergent one converge. Starting at $x_0$ with depth $m\ge1$, set $m_k=\min\{m,k+1\}$ and compute
\begin{align}
x_{k+1}&=\alpha_0^{k+1}q(x_k)+\sum_{j=1}^{m_k}\alpha_j^{k+1}x_{k+1-j},\label{intro-update}\\
(\alpha_0^{k+1},\ldots,\alpha_{m_k}^{k+1})
&\in\underset{\substack{\alpha_0,\ldots,\alpha_{m_k}\in\mathbb R\\\sum_{j=0}^{m_k}\alpha_j=1}}{\arg\min}
\left\|\alpha_0 g(q(x_k))+\sum_{j=1}^{m_k}\alpha_j g(x_{k+1-j})\right\|_{H'}.\label{intro-opt}
\end{align}
If there are several minimizers, choose any one. The coefficients minimize the norm of an affine combination of residuals, but we apply them to the iterates. For nonlinear $g$, the new residual generally differs from the combination in \eqref{intro-opt}.

Write $r_k=g(x_k)$ and $h_k=\n{r_k}$. For $h_k>0$ define the minimized factor
\begin{equation}\label{eq:intro-theta}
\theta_{k+1}=\frac{\n{\alpha_0^{k+1}g(q(x_k))+\sum_{j=1}^{m_k}\alpha_j^{k+1}g(x_{k+1-j})}}{h_k}.
\end{equation}
Near a root, $\theta_{k+1}$ predicts the actual ratio $h_{k+1}/h_k$ under the hypotheses of \citet{hrx26}. We study how these one-step predictions relate to long-term convergence. {\color{black} In particular, we ask:
\begin{enumerate}
\item Do the successive ratios converge?
\item If they oscillate, can the root factor $\lim_{n\to\infty}h_n^{1/n}$ still exist?
\item What convergence rate can be guaranteed uniformly over all sufficiently small initial residuals?
\end{enumerate}} We focus on depth one ($m=1$), which combines only $x_k$ and $q(x_k)$. {\color{black} Even in this simplest case, the ratios can oscillate with or without a root limit, and thus depth one is sufficient to reveal how several different asymptotic behaviors occur.} {\color{black} Depth-one NGMRES also has a natural interpretation as adaptive relaxation of the underlying iteration: it updates $x_k$ along the correction $q(x_k)-x_k$, choosing a relaxation parameter to minimize an affine model of the residual. This inexpensive scalar optimization selects a relaxation parameter at each step, so our results also describe the behavior of this adaptive relaxation strategy.}

{\color{black} Our main contributions distinguish uniform guarantees from the behavior of individual trajectories:
\begin{itemize}
\item Under local smoothness and coercivity assumptions, we identify the sharp uniform local convergence factor in finite dimensions with the worst-case upper root factor of the linearized residual iteration (Theorem~\ref{uniform}).
\item For normal linearizations, successive residual norm ratios converge along every sufficiently small nonterminating orbit (Section~\ref{sec:normal}). In contrast, nonnormal linearizations can give rise to more complicated asymptotic behavior.
\item Through explicit examples, we show that finite histories can conceal a change in the worst-case asymptotic rate (Section~\ref{sec:transient}). We also construct a smooth problem with a locally contractive underlying iteration for which the root convergence factor need not exist and the asymptotic behavior depends sensitively on the initial direction (Section~\ref{sec:exception}). In these examples the residuals still converge geometrically, even when their root factors fail to converge.
\end{itemize}}

An orbit \emph{terminates} if some $h_k=0$. Otherwise, averaging logarithms gives
\[
 \frac{1}{n}\log\frac{h_n}{h_0}=\frac{1}{n}\sum_{k=0}^{n-1}\log\frac{h_{k+1}}{h_k}.
\]
A reduction by a factor of $\exp(-cn)$ at just one of the first $n$ steps contributes $-c$ to this average, for any fixed $c>0$. Its weight in the empirical distribution of the ratios is only $1/n$. We will see how a smooth iteration can produce such reductions infinitely often, separated by long intervals of ordinary behavior.

{\color{black} Nonlinear Krylov acceleration has applications in multigrid and recirculating flows \citep{wo97,ow00}, image restoration \citep{cc03,sc05}, nonlinear optimization and tensor decomposition \citep{ds12,ds13,dhow16,riseth}, nonlinear solver composition \citep{brune}, Navier--Stokes iterations \citep{hr26,hr26b}, and PDE-constrained optimization \citep{hm25}. Studies address finite-window convergence, preconditioning, and acceleration \citep{he,hr26,hrx26,ds13,gh26,healt,heprec}. De Sterck and He \citeyearpar{dh} analyze stationary acceleration with fixed coefficients and predictions based on linearization and infinite windows; for finite-depth Anderson acceleration, they study directional differentiability of the augmented iteration and dependence on the initial iterate \citeyearpar{dh22}. See also \citep{dhk24,kds25} for linear fixed point problems and \citet{he} for finite-window NGMRES. Our analysis complements these studies by tracking the changing residual direction to connect one-step predictions with long-term convergence rates.}

{\color{black} To understand the iteration near the root, we linearize the residual produced by the underlying fixed point map. In residual coordinates, $g(q(x))=(I-A)g(x)+o(\n{g(x)})$, where $A$ is defined in \eqref{def-A}. Replacing the nonlinear residual correction by its linearization gives a model in which each step minimizes the residual norm over the affine line through $r$ in the direction $Ar$. This is precisely a step of GMRES restarted after every iteration, or GMRES(1). Its residual update provides the local model for depth-one NGMRES and allows us to relate the convergence of the nonlinear iteration to the dynamics of the linearized residual directions. For $r\ne0$, the model projects $r$ onto the orthogonal complement of $Ar$,}
\[
 F(r)=r-b(r)Ar,\qquad b(r)=\frac{\ip{Ar}{r}}{\n{Ar}^2}.
\]
We assume strict coercivity, $\ip{Ar}{r}\ge c_A\n r^2$ for some $c_A>0$,  and set $F(0)=0$. For $n$ iterations, write $F^n$ and define the worst-case upper root factor by
\begin{equation}\label{worst}
 R(A)=\sup_{\n{v}=1}\limsup_{n\to\infty}\n{F^n(v)}^{1/n}.
\end{equation}
Here the initial direction is fixed as $n\to\infty$. Section~\ref{sec:unif} asks whether choosing a worst direction at each horizon gives the same rate.

{\color{black} Vecharynski and Langou \citeyearpar{vl08} proved that successive cycle factors of restarted GMRES are nondecreasing for nonsingular normal matrices, and they realized arbitrary decreasing histories over a prescribed finite number of restart cycles \citeyearpar{vl09}. Section~\ref{sec:normal} adapts their adjoint argument to nonlinear steps using the self-commutator. For GMRES(1), He \citeyearpar{helinear} computed worst-case factors for symmetric $A$ and for skew-symmetric $I-A$. Up to positive scaling, these cases cover the real normal matrices in our planar class; here we consider the full class. For a planar matrix with singular symmetric part, Embree \citeyearpar{embree} exhibited interlaced sequences of directions leading to termination and stagnation; see also Zavorin, O'Leary, and Elman \citeyearpar{zoe}. In our setting, strict coercivity ensures geometric decay, but it does not by itself answer whether the root limit exists.}

{\color{black} This paper is arranged as follows. Section~\ref{sec:local} introduces the depth-one iteration and its linearized residual model, establishes local convergence, and identifies the sharp uniform local convergence factor. In Section~\ref{sec:normal}, we study convergence of successive residual reduction factors, with particular attention to normal linearizations. Section~\ref{sec:planar} analyzes the planar model, characterizes the worst-case asymptotic factor and its discontinuities, and examines how finite histories can conceal the asymptotic behavior. In Section~\ref{sec:exception}, we construct examples for which the root convergence factor does not exist and investigate the dependence on the initial direction and persistence under perturbations. Section~\ref{sec:conclusions} presents conclusions and open questions. Appendix~\ref{app:construct} supplies estimates used in the construction of prescribed root factors, and Appendix~\ref{app:supplement} provides additional numerical examples and estimates.}

\section{\textcolor{black}{Local convergence and the sharp uniform rate}}\label{sec:local}

{\color{black} We first derive the depth-one residual iteration and its linearized GMRES(1) model. Although this model approximates each nonlinear step near the root, its long-term predictions require additional justification. The main result of this section identifies the sharp uniform local rate of the nonlinear iteration with the worst-case asymptotic rate of the model in finite dimensions.}

The analysis in this paper is local to $x^*$, and constants $C>0$ may vary at each occurrence but are independent of $k$. For a concrete interpretation of the Hilbert space setting, one may take $H=H'=\mathbb R^n$ with Euclidean norms, or use the weighted residual norm $\n{r}^2=r^T K^{-1}r$ for a symmetric positive definite matrix $K$, as in the elliptic example.

\subsection{Notation and the depth-one NGMRES iteration}

We denote the inner product and norm on $H$ by $(\cdot,\cdot)$ and $\|\cdot\|$, respectively, and distinguish their counterparts on $H'$ by attaching the subscript $H'$ to both.

At depth one ($m=0$ in Algorithm~3.1 of \citet{hrx26}) we use no acceptance safeguard. Put $\alpha_{k+1}=\alpha_0^{k+1}$ and
$d_k=r_k-g(q(x_k))$. Equations \eqref{intro-update}--\eqref{intro-opt} reduce to
\begin{equation}\label{depthone-opt}
 \alpha_{k+1}=\arg\min_{\alpha\in\mathbb R}\n{r_k-\alpha d_k},\qquad
 x_{k+1}=x_k+\alpha_{k+1}(q(x_k)-x_k).
\end{equation}
When $r_k,d_k\ne0$, the minimizing affine residual is orthogonal to $d_k$, which gives
\begin{equation}\label{angle-step}
 \alpha_{k+1}=\frac{\ip{d_k}{r_k}}{\n{d_k}^2},\qquad
 \theta_{k+1}=\frac{\n{r_k-\alpha_{k+1}d_k}}{h_k}
 =\sin\angle(r_k,d_k).
\end{equation}

Testing $\alpha=0,1$ gives $\theta_{k+1}\le\min\{1,\n{g(q(x_k))}/h_k\}$. If $d_k=0$, take $\alpha_{k+1}=0$. Near the root this occurs only at $r_k=0$, as shown below. After termination at step $k$ set $x_j=x_k$ and $r_j=0$ for $j\ge k$. Ratio limits concern nonterminating orbits.

\subsection{Linearization of the nonlinear residual iteration}

Let $g,q$ be locally $C^{1,\nu}$ with $0<\nu\le1$. Set $G=g'(x^*)$, $Q=q'(x^*)$ and suppose $G$ is a bounded isomorphism. With $e_k=x_k-x^*$ we have
\[
 r_k=Ge_k+O(\|e_k\|^{1+\nu}),\qquad
 d_k=G(I-Q)e_k+O(\|e_k\|^{1+\nu}).
\]
Here $(g\circ q)'(x^*)=GQ$. By the inverse function theorem every small $r$ determines a unique $x=g^{-1}(r)$ near $x^*$. Thus $\|e_k\|=O(h_k)$ and $e_k=G^{-1}r_k+O(h_k^{1+\nu})$.

In residual coordinates the preliminary step $r\mapsto g(q(g^{-1}(r)))$ has derivative $GQG^{-1}$ at zero. Subtracting it from the identity gives
\begin{equation}\label{def-A}
 A=I-GQG^{-1}=G(I-Q)G^{-1},\qquad
 d_k=Ar_k+O(h_k^{1+\nu}).
\end{equation}

\begin{assumption}\label{ass:standing}
Let $g(x^*)=0$ and $q(x^*)=x^*$. Assume the following.

\begin{enumerate}
\item $g$ and $q$ are $C^{1,\nu}$ in a neighborhood of $x^*$, for some $0<\nu\le1$.
\item $G=g'(x^*)$ is a bounded isomorphism from $H$ to $H'$.
\item There exist positive constants $c_A$ and $C_A$, with $c_A\le C_A$, such that the operator $A$ defined in \eqref{def-A} satisfies
\begin{equation}\label{coer}
\begin{aligned}
 \ip{Ar}{r}&\ge c_A\n{r}^2 \quad \forall r\in H',\\
 \|A\|_{\mathcal L(H')}&\le C_A.
\end{aligned}
\end{equation}
\end{enumerate}
\end{assumption}

Coercivity requires the symmetric part of $A$ to be bounded below by $c_A I$ in the residual inner product, which in finite dimensions amounts to positive definiteness. {\color{black} In particular, $\|Ar\|_{H'}\ge c_A\|r\|_{H'}$, so the linearized correction is uniformly bounded away from zero relative to the residual. The lower bound keeps the relaxation coefficients bounded near the root. Strict coercivity, together with boundedness of $A$, also yields a uniform reduction for each step of the linearized residual iteration.} Replacing $d_k$ by $Ar_k$ in the minimization gives the GMRES(1) projection $F$ in the introduction. Its \emph{predicted factor} is
\[
 \phi(r)=\frac{\n{F(r)}}{\n r}=\sin\angle(r,Ar)\qquad(r\ne0).
\]
The linear step terminates exactly on real eigenlines, since $Ar=\lambda r$ gives $b(r)=1/\lambda$ and $F(r)=0$. Nonlinear steps can have $\theta_{k+1}=0$ without terminating. For $g(x)=x+x^2$, $q(x)=x/2$ and $x_k>0$, \eqref{angle-step} gives $\theta_{k+1}=0$ but $x_{k+1}=x_k^2/(2+3x_k)>0$.

\subsection{Accuracy of the prediction}

For small $h_k>0$, \eqref{def-A} and coercivity give $\n{d_k}\ge c_A h_k/2$, so $|\alpha_{k+1}|\le2/c_A$. Scaling $d_k,r_k$ by $1/h_k$ in \eqref{angle-step} gives $\alpha_{k+1}=b(r_k)+O(h_k^\nu)$. Put $w_k=q(x_k)-x_k=O(h_k)$. Taylor expansion gives
\[
 \begin{aligned}
 -d_k &=g(q(x_k))-r_k=g'(x_k)w_k+O(h_k^{1+\nu}),\\
 r_{k+1}-r_k&=\alpha_{k+1}g'(x_k)w_k+O(h_k^{1+\nu}).
 \end{aligned}
\]
Subtract $\alpha_{k+1}$ times the first line from the second to cancel the linear terms. Thus
\begin{equation}\label{dyn}
\begin{aligned}
 r_{k+1}&=F(r_k)+O(h_k^{1+\nu}),\\
 \theta_{k+1}&=\phi(r_k)+O(h_k^\nu),\\
 \frac{h_{k+1}}{h_k}&=\theta_{k+1}+O(h_k^\nu).
\end{aligned}
\end{equation}
{\color{black} The first estimate compares the actual nonlinear residual with its linearized model. The second compares the minimized residual factor with its linearized prediction, and the third compares the minimized factor with the actual residual reduction.} These errors are additive. When $\phi(r_k)$ is small, \eqref{dyn} need not control the relative error in the reduction or the error in its logarithm. {\color{black} In particular, an additive error that is small in absolute terms need not be small relative to an exceptionally strong residual reduction.}
\subsection{Local decay and root factors}\label{sec:decay}

The definition of $\phi$ and coercivity give
\[
 \phi(r)^2=1-\frac{\ip{Ar}{r}^2}{\n{Ar}^2\n{r}^2}
 \le 1-\frac{c_A^2}{C_A^2}.
\]

Fix $\eta\in(\sqrt{1-c_A^2/C_A^2},1)$. For small residuals \eqref{dyn} gives $h_{k+1}\le\eta h_k$. To justify induction, choose a residual ball whose inverse lies inside the inverse-function neighborhood of $x^*$. Bounded coefficients keep the next iterate in that neighborhood if the ball is small enough. Contraction keeps the residual in the ball. Thus $\sum_{k\ge0}h_k^\nu<\infty$.

For self-adjoint $A$ with spectrum in $[c_A,C_A]$, testing $2/(c_A+C_A)$ in the minimization gives $\phi(r)\le(C_A-c_A)/(C_A+c_A)$. If $GQG^{-1}$ is self-adjoint with spectrum in $[0,\sigma]$, $\sigma<1$, this becomes $\sigma/(2-\sigma)$. For nonnormal operators the spectral radius alone gives no such bound.

To describe a single orbit, define its lower and upper root factors by
\[
 \rho_-=\liminf_{k\to\infty}h_k^{1/k},\qquad
 \rho_+=\limsup_{k\to\infty}h_k^{1/k}.
\]
We write $\rho_*$ for their common value when they agree. If $\theta_*=\lim_k\theta_{k+1}$ exists, then $h_{k+1}/h_k\to\theta_*$ by \eqref{dyn}, so $\rho_*=\theta_*$. For $\theta_*>0$ average the logarithms of the ratios. For $\theta_*=0$ eventually every ratio lies below any prescribed positive bound. Section~\ref{sec:planar} shows that the converse fails, and Section~\ref{sec:exception} shows that $\rho_*$ itself need not exist.

\subsection{The sharp uniform estimate}\label{sec:unif}
A slow step may be followed by a fast one. For $n\ge1$ write $F_A=F$ and define
\[
 M_n(A)=\sup_{\|v\|_{H'}=1}\|F_A^n(v)\|_{H'},\qquad R_n(A)=M_n(A)^{1/n}.
\]
Unlike $R(A)$ in \eqref{worst}, $R_n(A)$ allows a different worst direction at each horizon. We often suppress $A$. For the actual residual update $T(r)=g(x_+)$, where $x=g^{-1}(r)$ and $x_+$ is the depth-one update, set $T(0)=0$ and define $R_{\mathrm{loc}}(T)$ as the infimum of all $\gamma\in(0,1)$ for which some $C,h_{\mathrm{loc}}>0$ satisfy
\[
 \|T^n(r)\|_{H'}\le C\gamma^n\|r\|_{H'}\qquad (\|r\|_{H'}<h_{\mathrm{loc}},\ n\ge0).
\]
{\color{black} The preceding local estimates hold in the Hilbert-space setting. The identification below of the sharp rate with the worst upper root factor over fixed directions uses finite-dimensional compactness.}

\begin{theorem}[Sharp uniform local rate]\label{uniform}
In finite dimensions, Assumption~\ref{ass:standing} gives the sharp local rate through the identity
\begin{equation}\label{rate-identity}
  \displaystyle R(A)=\lim_{n\to\infty}R_n(A)=\inf_{n\ge1}R_n(A)=R_{\mathrm{loc}}(T).
\end{equation}
In particular $R$ is upper semicontinuous on the strictly coercive class, and every sufficiently small initial residual satisfies $\limsup_n\|T^n(r)\|_{H'}^{1/n}\le R(A)$.
\end{theorem}
{\color{black} Thus every rate strictly larger than $R(A)$ and less than one gives a uniform geometric bound for all sufficiently small initial residuals, while no smaller rate can do so. The theorem does not assert that the bound holds at $R(A)$ or that a nonlinear orbit attains this rate.}
\begin{proof}
Since $F(cv)=cF(v)$ for real $c$, $M_{m+n}\le M_mM_n$. The submultiplicative limit formula gives $B:=\lim R_n=\inf R_n$, including the case $M_m=0$ for some $m$. Clearly $R\le B$. Fix $R<\gamma<1$. Each unit vector $v$ has an integer $m(v)\ge1$ such that $\|F^{m(v)}(v)\|_{H'}<\gamma^{m(v)}$. The strict inequality persists near $v$. A finite subcover gives a common bound $b$ on these block lengths. Starting in any direction, concatenate such blocks, renormalizing at their endpoints unless the residual vanishes. Stop before a block would exceed $n$. At most $b-1$ steps remain, each nonexpanding in norm. Thus $M_n\le\gamma^{n-b+1}$. Hence $B\le\gamma$ and, as $\gamma\downarrow R$, $B=R$.

We now transfer a \emph{fixed} block to the nonlinear iteration. For each $m$ we claim
\begin{equation}\label{iterate}
 T^m(r)=F^m(r)+O_m(\|r\|_{H'}^{1+\nu}).
\end{equation}
Indeed $F$ is Lipschitz. Its derivative off zero is uniformly bounded by the quotient rule using $\|Ar\|_{H'}\ge c_A\|r\|_{H'}$ and homogeneity. Integrate on a segment, splitting at zero if necessary. Now use \eqref{dyn}, local contraction and induction. For $B<\gamma<1$ choose $m$ with $M_m<\gamma^m$. By \eqref{iterate}, on a sufficiently small invariant residual ball from Section~\ref{sec:decay} we have $\|T^m(r)\|_{H'}\le\gamma^m\|r\|_{H'}$. Splitting $n$ into full blocks and a remainder gives the local estimate with $C=\gamma^{1-m}$. Conversely, any such estimate at rate $\gamma$, applied to $r=\ee v$ and divided by $\ee>0$, yields $M_n\le C\gamma^n$ by taking $\ee\downarrow0$ for each fixed $n$. Thus $R_{\mathrm{loc}}(T)=B$.

Every orbit starting in the original contracting ball eventually enters each smaller ball, so its upper root factor is at most $B$. In finite dimension $F_A(r)$ is jointly continuous in $(A,r)$, even at $r=0$ since $\|F_A(r)\|_{H'}\le\|r\|_{H'}$. Each $R_n$ is continuous by compactness. Their infimum is upper semicontinuous.
\end{proof}

The limit $B$ is the Bonsall spectral radius of $F_A$ \citep{mpn,agn}. The block argument also gives $R_{\mathrm{loc}}(T)=B$ in a Hilbert space. Our proof of $B=R(A)$, however, uses compactness of the unit sphere and therefore applies in finite dimensions.

\section{Convergence of step-wise residual reduction factors}\label{sec:normal}

{\color{black} The sharp uniform rate in Section~\ref{sec:local} describes the worst local behavior over initial residuals. We now turn to individual trajectories and ask whether their successive residual reduction factors converge. Our main result shows that they do for sufficiently small nonterminating orbits when the linearized residual correction is normal; more generally, it gives conditions involving the self-commutator that ensure convergence.}

Write $A^*$ for the adjoint in the residual inner product and $D=A^*A-AA^*$ for the self-commutator. An operator is normal if $D=0$ and hyponormal if $D\succeq0$. In finite dimensions $\operatorname{tr}D=0$, so these conditions coincide. The distinction matters on a Hilbert space of infinite dimension.

For a preconditioned step $q(x)=x-B(x)g(x)$ let $B(x):H'\to H$ be bounded linear and continuous in operator norm at $x^*$. Since $g(x^*)=0$, we obtain
\begin{equation}\label{preconditioned-A}
 Q=I-B(x^*)G,\qquad A=GB(x^*).
\end{equation}
This covers Richardson, gradient and many Picard iterations. We adapt the adjoint comparison of \citet{vl08} to control the effect of the nonlinear terms.

\paragraph{Gradient iterations}

Let $g=\mathcal E'$ for an energy with bounded coercive Hessian $G$ at the root. Write $\mathcal R:H\to H'$ for the Riesz isomorphism and $\langle\cdot,\cdot\rangle$ for duality. The gradient step $q(x)=x-\omega\mathcal R^{-1}g(x)$ with $\omega>0$ gives $A=\omega G\mathcal R^{-1}$. Since $\ip{Ar}{s}=\omega\langle G\mathcal R^{-1}r,\mathcal R^{-1}s\rangle$, $A$ inherits symmetry and coercivity from $G$.

Examples for strongly convex energies include diffusion-reaction problems with monotone reactions \citep{bahlibi25} and regularized diffusion problems such as relaxed $p$-Poisson equations \citep{dftw20}. Section~\ref{sec:mode} gives an elliptic example.

\subsection{An adjoint comparison}

Define $\phi_*(r)=\min_{\beta\in\mathbb R}\n{r-\beta A^*r}/\n r$ for $r\ne0$. Like $\phi$, it depends only on direction. Both functions are Lipschitz on the unit sphere with constant $1+C_A/c_A$. Indeed, coercivity bounds either minimizing coefficient by $1/c_A$ in absolute value. Use the minimizer for one unit vector as a trial coefficient for the other, then reverse the roles of the vectors.

\begin{lemma}\label{adj}
If $s=F(r)\ne0$, then $\phi_*(s)\ge\phi(r)$.
\end{lemma}
\begin{proof}
Since $\ip{s}{Ar}=0$ and $\ip{s}{r}=\n{s}^2$, for every $\beta\in\R$,
\begin{equation}\label{adjoint-id}
 \ip{s-\beta A^*s}{r}=\n{s}^2.
\end{equation}
At the minimizing $\beta$, Cauchy--Schwarz gives $\n{s}^2\le\phi_*(s)\n{s}\n r$. Divide by $\n{s}\n r$ to obtain the claim.
\end{proof}
\begin{lemma}\label{pert}
Under Assumption~\ref{ass:standing}, for sufficiently small $h_0$ there is a constant $c>0$ such that whenever $h_{k+1}>0$, $\phi_*(r_{k+1})^2\ge\phi(r_k)^2-c h_k^\nu$.

\end{lemma}
\begin{proof}
The difficulty is that normalization can amplify errors when the predicted factor is small. Set $a_k=\phi(r_k)$ and $b_k=\phi_*(r_{k+1})$. We need only consider $a_k>b_k$. By \eqref{dyn} and $\n{F(r_k)}=a_k h_k$,
\[
 \Biggl\lVert \frac{r_{k+1}}{h_{k+1}}-\frac{F(r_k)}{\n{F(r_k)}} \Biggr\rVert_{H\prime}
 \le\frac{2\n{r_{k+1}-F(r_k)}}{\n{F(r_k)}}\le C h_k^\nu/a_k .
\]
Lemma~\ref{adj} and the Lipschitz bound give $a_k-b_k\le C h_k^\nu/a_k$. Passing to squares cancels the small denominator, since $a_k+b_k\le2a_k$.
\end{proof}

For $h_k>0$, set $v_k=r_k/h_k$. For a unit vector $v$, $\ip{A^*v}{v}=\ip{Av}{v}$ gives $\phi_*(v)^2=1-\ip{Av}{v}^2/\n{A^*v}^2$. Subtract this from the formula for $\phi(v)^2$ to obtain
\begin{equation}\label{identity}
\begin{gathered}
\phi(v)^2-\phi_*(v)^2=w(v)\ip{Dv}{v} \\
w(v)=\frac{\ip{Av}{v}^2}{\n{Av}^2\n{A^*v}^2}.
\end{gathered}
\end{equation}
Coercivity and Cauchy--Schwarz give $c_A^2/C_A^4\le w(v)\le 1/c_A^2$.
{\color{black} The following inequality shows how the self-commutator controls changes in the minimized residual factors, up to a summable nonlinear error.}

\begin{theorem}[Commutator inequality]\label{main}
Under Assumption~\ref{ass:standing}, for sufficiently small $h_0$ and all $k$ with $h_{k+1}>0$,
\begin{equation}\label{comm}
\theta_{k+2}^2\ge\theta_{k+1}^2+w(v_{k+1})\ip{Dv_{k+1}}{v_{k+1}}-C h_k^\nu.
\end{equation}
\end{theorem}
{\color{black} In particular, when $D\succeq0$, the squared minimized factors can decrease only by the error term $C h_k^\nu$, which is summable by local geometric decay. This approximate monotonicity leads to convergence.}
\begin{proof}
Apply \eqref{identity} at $v_{k+1}$. By homogeneity,
\begin{align*}
 \phi(r_{k+1})^2
 &=\phi_*(r_{k+1})^2+w(v_{k+1})\ip{Dv_{k+1}}{v_{k+1}}\\
 &\ge \phi(r_k)^2+w(v_{k+1})\ip{Dv_{k+1}}{v_{k+1}}-Ch_k^\nu.
\end{align*}

The inequality uses Lemma~\ref{pert}. By \eqref{dyn}, replacing the two squared predictions by the corresponding squared minimized factors costs at most $C(h_k^\nu+h_{k+1}^\nu)$. Local contraction reduces this to $O(h_k^\nu)$, giving \eqref{comm}.
Thus the commutator controls the possible loss of monotonicity up to a summable error.
\end{proof}
{\color{black} The next theorem transfers this comparison to the nonlinear iteration. In particular, normality of the linearized correction guarantees convergence of both the minimized factors and the actual residual ratios along every sufficiently small nonterminating orbit.}
\begin{theorem}[\textcolor{black}{Convergence of residual reduction factors}]\label{conv}
Under Assumption~\ref{ass:standing}, let a nonterminating orbit start sufficiently close to $x^*$. If $D\succeq0$ (hyponormality), then $\theta_{k+1}\to\theta_*$, $h_{k+1}/h_k\to\theta_*$, and $\n{D^{1/2}v_k}\to0$. For $D=D_+-D_-$ decomposed into positive and negative parts, if $\sum_k\n{D_-^{1/2}v_k}^2<\infty$ then both rates converge and $\n{|D|^{1/2}v_k}\to0$.

\end{theorem}
\begin{proof}
By \eqref{comm} and the bounds on $w$, with a constant $C$ independent of $k$,
\[
 \theta_{k+2}^2-\theta_{k+1}^2+\mathrm{err}_k\ge
 \frac{c_A^2}{C_A^4}\n{D_+^{1/2}v_{k+1}}^2,\quad
 \mathrm{err}_k=c_A^{-2}\n{D_-^{1/2}v_{k+1}}^2+Ch_k^\nu.
\]
The errors $\mathrm{err}_k$ are summable by hypothesis and local geometric decay. Thus $\theta_{k+1}^2+\sum_{j<k}\mathrm{err}_j$ is bounded and nondecreasing. Its increments dominate the right side, so that side is summable. Now $|D|=D_++D_-$ gives the commutator limit. Subtracting the partial sums and taking square roots proves convergence of $\theta_{k+1}$. By \eqref{dyn} the actual ratios have the same limit. Hyponormality gives $D_-=0$.
\end{proof}

The summability test depends on the orbit. In a direct sum of a normal and a nonnormal block, a linear orbit in the normal block has $D_-v_k=0$ throughout.

\subsection{Active spectral components}

Suppose $H$ is finite-dimensional, $A$ is self-adjoint and $\theta_*>0$. For unit $w$ with $F(w)\ne0$ set $\Psi(w)=F(w)/\n{F(w)}$. Let $v$ be an accumulation point of $v_k$. Since $\phi(v)=\theta_*>0$, $\Psi$ is continuous near $v$. By \eqref{dyn}, $\Psi(v)$ is also an accumulation point with rate $\theta_*$. Self-adjointness gives $\phi_*(F(v))=\phi(\Psi(v))=\theta_*=\phi(v)$. Thus equality holds in Lemma~\ref{adj}, making $F(F(v))$ parallel to $v$. Taking $r=v$, $s=F(v)$ and $\beta=b(s)$ in \eqref{adjoint-id} gives $F(F(v))=\theta_*^2v$. Thus $\Psi^2(v)=v$. With $b=b(v)$ and $c=b(F(v))$,
\[
 [bcA^2-(b+c)A+(1-\theta_*^2)I]v=0.
\]

Each active eigenvalue, meaning one whose eigenspace has a nonzero component of $v$, is a root of this quadratic. Since $b,c>0$, there are at most two. A single component would give rate zero. Denote the two eigenvalues by $\lambda_i,\lambda_j$ and their orthogonal projections by $E_i,E_j$. Setting $\chi=\n{E_jv}^2/\n{E_iv}^2$ gives
\begin{equation}\label{two-modes}
 \theta_*^2=\frac{(\lambda_j-\lambda_i)^2\chi}{(1+\chi)(\lambda_i^2+\lambda_j^2\chi)}.
\end{equation}
The maximum occurs at $\chi=\lambda_i/\lambda_j$ and equals $((\lambda_j-\lambda_i)/(\lambda_j+\lambda_i))^2$. This describes each accumulation direction separately. It does not establish convergence of the full sequence to a single two-cycle.

For a real normal matrix let $v$ be an accumulation direction with $\theta_*>0$. Set $b=b(v)$ and choose $c$ to minimize $\n{F(v)-cA^*F(v)}$. Since $\phi_*=\phi$, the same equality argument gives $(I-cA^*)(I-bA)v=\theta_*^2v$. Hence $(1-c\bar\lambda)(1-b\lambda)=\theta_*^2$ for each active eigenvalue. If any is nonreal, the imaginary part gives $b=c$, placing all active eigenvalues on $|1-b\lambda|=\theta_*$.

For example, take the direct sum of
$0.2$ and
$\left(\begin{smallmatrix}0.5&-0.3\\0.3&0.5\end{smallmatrix}\right)$.
Let $\hat v$ be a unit initial residual with squared
component $3/5$ in the real eigenspace.
Then $\ip{A\hat v}{\hat v}=0.32$,
$\n{A\hat v}^2=0.16$, and $b(\hat v)=2$.
All three eigenvalues satisfy $|1-2\lambda|=0.6$.
Each linear step preserves the relative weights while
rotating the planar component and reducing the norm
by the same factor $0.6$.

\begin{figure}[tbp]\centering
\includegraphics[width=.46\linewidth]{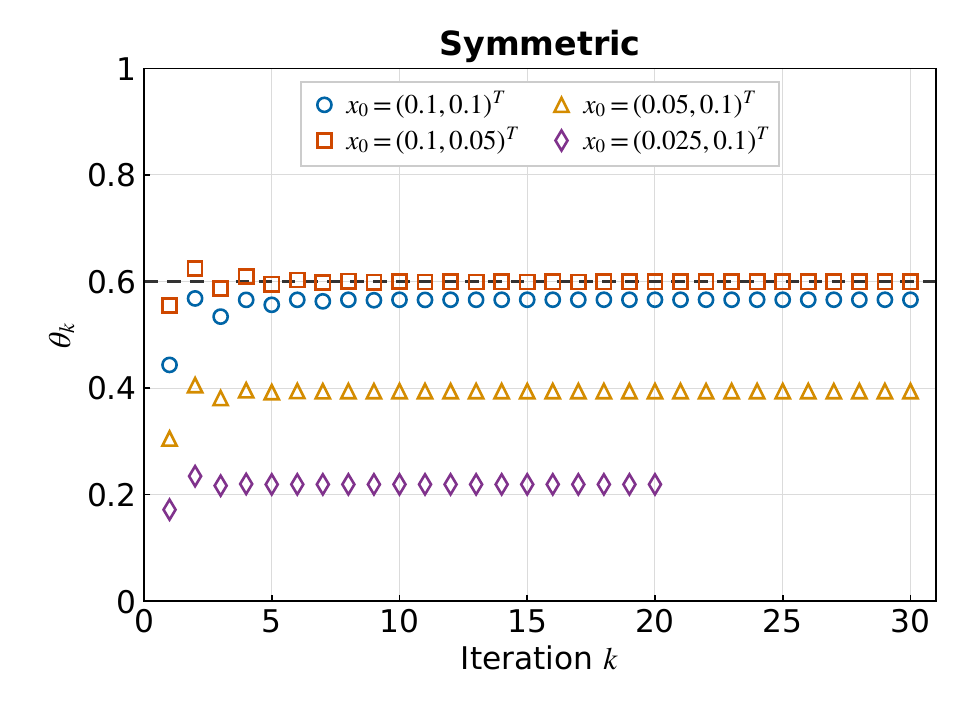}\hfill\includegraphics[width=.46\linewidth]{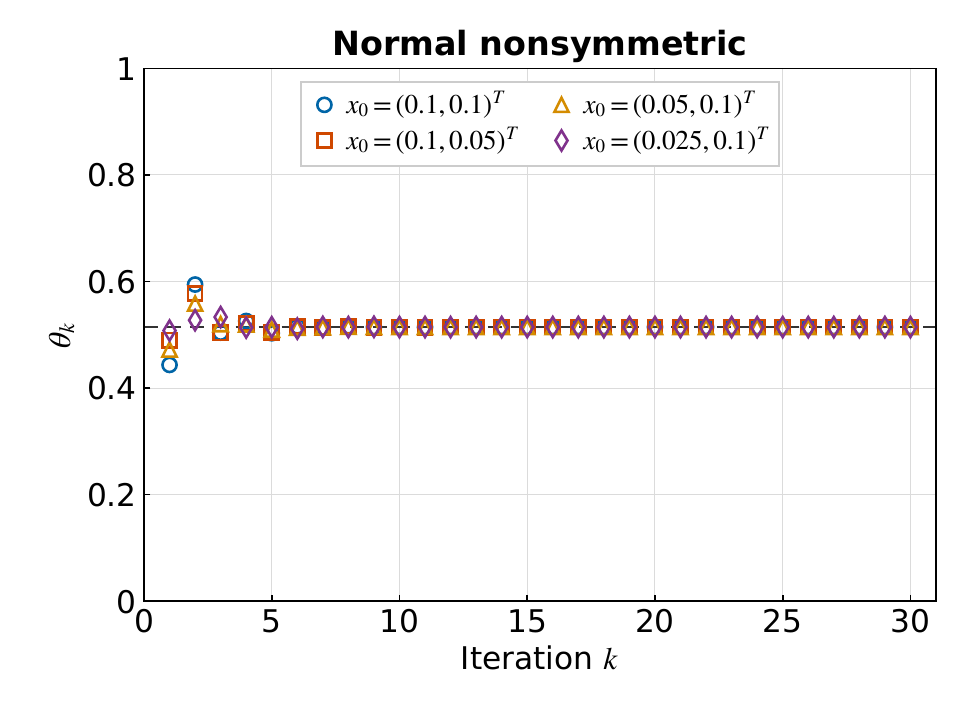}
\caption{Minimized factors for $B_1$ (left) and $B_2$ (right). The dashed lines show the asymptotic upper bound on the left and the exact limit on the right.}\par\smallskip\begingroup\raggedright\small\noindent\textbf{Alt text:} Two plots of minimized residual factors versus iteration for several initial guesses. For the symmetric matrix the factors approach different values below the 0.6 bound; for the nonsymmetric normal matrix the curves approach the same limit.\par\endgroup\label{fig:normal-main}\end{figure}

\paragraph{Numerical illustrations} For $g(x)=(x_1+x_1x_2,x_2+x_1^2)^T$ and $q(x)=x-Bg(x)$, take $B_1=\diag(0.2,0.8)$ and $B_2=\left(\begin{smallmatrix}0.5&-0.3\\0.3&0.5\end{smallmatrix}\right)$. Here $A=B$. Figure~\ref{fig:normal-main} contrasts the different factors for $B_1$ (asymptotic bound $0.6$) with a common limit for $B_2$. Indeed $B_2^TB_2=0.34I$ and $B_2+B_2^T=I$, so $\phi\equiv3/\sqrt{34}$. Section~\ref{sm:simple} gives residual histories.

\subsection{A two-mode test for an elliptic equation}\label{sec:mode}
{\color{black} We next test the two-mode spectral prediction on a nonlinear elliptic problem, illustrating how the local analysis relates to a discretized partial differential equation.}

On the unit square solve $-\Delta u+u^3=f$ with zero Dirichlet data. In $H=H^1_0((0,1)^2)$ with the gradient inner product the weak residual has symmetric coercive derivative since $3u^2\ge0$. For a conforming finite element discretization let $K_h$ be the stiffness matrix and $J_h$ the Jacobian at the solution $u_h^*$. The relaxed gradient step gives $A=\omega J_h K_h^{-1}$, self-adjoint in the residual inner product $r^T K_h^{-1}s$.

Let $\lambda_1<\lambda_2$ be the two largest eigenvalues of $J_hz_i=\lambda_i K_hz_i$ with $K_h$-orthonormal eigenvectors $z_i$. The spectrum lies in $[1,\lambda_2]$, so $\omega=2/(1+\lambda_2)$ minimizes the Richardson bound on that interval. For $\delta>0$ take
\[
 u_0=u_h^*+\frac{\delta}{\sqrt2}(z_1/\lambda_1+z_2/\lambda_2).
\]
The factors $1/\lambda_i$ give equal weights in the linearized residual modes $K_hz_i$. In the exact two-mode iteration the squared weight ratio alternates between $\chi$ and $(\lambda_1/\lambda_2)^2/\chi$, leaving \eqref{two-modes} unchanged. The common scale $\omega$ cancels from that formula.

For the Gaussian source and mesh of Section~\ref{elliptic-example} ($h=1/64$), we find $\lambda_1\simeq1.73480$ and $\lambda_2\simeq3.89823$. With $\chi=1$, \eqref{two-modes} predicts $0.358529$. At $\delta=10^{-2}$ we find $(\theta_5,\theta_{10})=(0.358564,0.358566)$. At $\delta=10^{-4}$ both round to $0.358530$. Other modes may enter, so these tests cannot identify the eventual active pair. Table~\ref{tab:mode} checks both $O(h_0)$ errors in \eqref{dyn}.

\begin{figure}[tbp]\centering\includegraphics[width=.4224\linewidth]{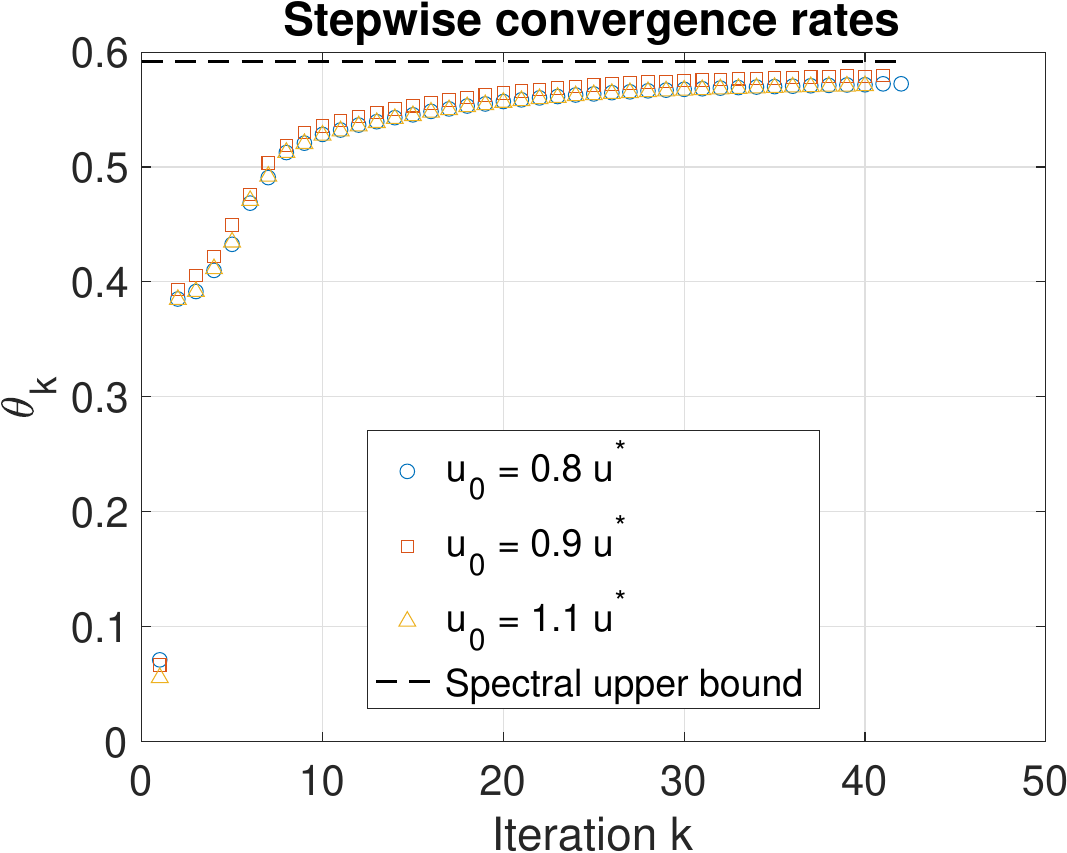}
\caption{Minimized factors for three initial guesses in the elliptic problem. The dashed line gives the spectral bound. Figure~\ref{fig:elliptic-rates} shows the residual norms.}\par\smallskip\begingroup\raggedright\small\noindent\textbf{Alt text:} Minimized residual factors versus iteration for three initial guesses in the elliptic problem, with a horizontal line marking the spectral bound. The factors approach values just below the bound.\par\endgroup\label{fig:elliptic-main}\end{figure}

For the collinear starts $0.8u_h^*$, $0.9u_h^*$ and $1.1u_h^*$, the observed factors reach $0.57$--$0.58$, just below the estimated bound $0.59$ (Figure~\ref{fig:elliptic-main}).

\section{\textcolor{black}{Sharp asymptotic rates, discontinuities, and long transients}}\label{sec:planar}

{\color{black} Section~\ref{sec:local} established that the sharp uniform local convergence factor is determined by the linearized residual iteration. We now investigate how that factor depends on the linearization and how accurately a finite convergence history can reveal it. An explicit analysis shows that the sharp factor can be discontinuous: an arbitrarily small change in the linearization can substantially change the asymptotic rate, while finite histories remain close for many iterations. We quantify both the change in rate and the transient time scale. The two-dimensional setting makes a complete analysis of these phenomena possible.}

Periodic directions also occur in gradient methods \citep{akaike,hdlz} and restarted conjugate gradients \citep{flt,cst}. For restarted GMRES and GMRES(1) see \citet{bjm,helinear}.

\subsection{From a projection to a rotation}\label{sec:rotation}

{\color{black} The linearized residual norm changes by a factor determined by its current direction. In two dimensions, a change of coordinates makes the evolution of residual directions a rotation, so the long-term rate depends on how the rotation samples these factors.}

Use an oriented orthonormal basis of $H'$ so residual norms are Euclidean. Write $[r]$ for the line through $r\ne0$. Set
\[
 J=\begin{pmatrix}0&-1\\1&0\end{pmatrix},\quad
 S=(A+A^T)/2,\quad A=S+\kappa J,\quad L=JA .
\]
Since $J$ rotates by $\pi/2$, $F(r)$ is the orthogonal projection of $r$ onto $[Lr]$. In particular, $[F(r)]=[Lr]$ whenever $F(r)\ne0$.

Coercivity gives $S\succ0$. Since $A^TA-AA^T=2\kappa(SJ-JS)$ and a symmetric matrix commutes with $J$ only if scalar, normality means $\kappa=0$ or $S=sI$. In the latter case $I-A/s$ is skew-symmetric and $F_{A/s}=F_A$ by projection. For general $S$, put $P=S^{-1/2}$. Using $J^2=-I$ and $BJB^T=(\det B)J$ gives
\[
 P^{-1}LP=S^{1/2}J(S+\kappa J)S^{-1/2}
 =S^{1/2}JS^{1/2}-\kappa I=\sqrt{\det S}\,J-\kappa I .
\]
Since $\det A=\det S+\kappa^2$, this is a scaled counterclockwise rotation $U_\psi$,
\begin{equation}\label{rotation}
 P^{-1}LP=\sqrt{\det A}\,U_\psi,\qquad
 \cot\psi=-\kappa/\sqrt{\det S},\qquad 0<\psi<\pi .
\end{equation}
For an upper triangular $A$ this gives $\cos\psi=A_{12}/(2\sqrt{A_{11}A_{22}})$.

\begin{figure}[tbp]
\centering
\includegraphics[width=.85\linewidth]{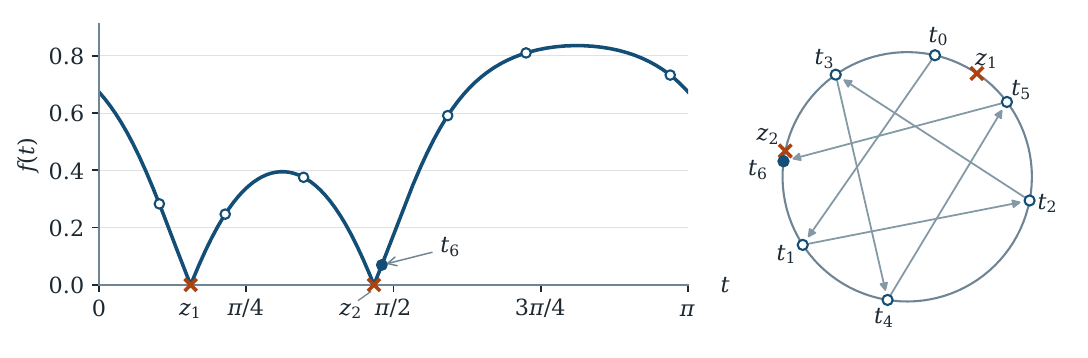}
\caption{One-step factors and phases for the matrix in Theorem~\ref{counter}. Crosses mark the zeros $z_1<z_2$ of $f$ in $[0,\pi)$. On the right, $t_k=t_0+k\psi\bmod\pi$ is plotted at angle $2t_k$ so that one circuit represents all lines. The filled dot at $t_6=z_2+0.042$ gives $f(t_6)\simeq0.070$ on the left.}\par\smallskip\begingroup\raggedright\small\noindent\textbf{Alt text:} A graph of the one-step factor against phase has two zeros. A second panel shows seven successive phases on a circle; the last is close to one zero and has a small factor.\par\endgroup\label{fig:phase}
\end{figure}

Choose the oriented basis so that $S=\diag(s_1,s_2)$ with $0<s_1\le s_2$. Put
\[
 v(t)=P(\cos t,\sin t)^T,\qquad \widehat v(t)=v(t)/\|v(t)\|_2,\quad
 a=\frac{s_2-s_1}{s_2+s_1},\qquad b_0=\cos\psi .
\]
We call $t$ modulo $\pi$ the \emph{phase} of the line $[\widehat v(t)]$. By \eqref{rotation}, $Lv(t)=\sqrt{\det A}\,v(t+\psi)$. Thus each nonterminating linear step advances the phase by $\psi$. Projecting onto the new line gives the signed multiplier $m(t)$,
\[
 F(\widehat v(t))=m(t)\widehat v(t+\psi),\qquad m(t)=\widehat v(t)^T \widehat v(t+\psi).
\]
{\color{black} Normalizing the dot product gives the predicted factor $f(t)=\phi(\widehat v(t))$:}
\begin{equation}\label{phase}
 f(t)=|m(t)|=
 \frac{|b_0+a\cos(2t+\psi)|}
 {\sqrt{(1+a\cos2t)(1+a\cos(2t+2\psi))}}.
\end{equation}
Its zeros represent precisely the real eigenlines of $A$. Figure~\ref{fig:phase} shows how a visit near one of these lines produces a small factor. By homogeneity,
\begin{equation}\label{product}
 \|F^n(\widehat v(t))\|_2=\prod_{j=0}^{n-1} f(t+j\psi),
\end{equation}
also after termination, when both sides vanish. {\color{black} The phase and ordinary polar angle are related by a smooth change of variables with derivative bounded above and below by positive constants; consequently, they have the same null sets.}

\subsection{Persistence of a positive cycle}
Fix an integer $p\ge2$. On a sufficiently small nonterminating orbit suppose $\theta_{jp+i+1}\to\tau_i>0$ as $j\to\infty$ for $0\le i<p$. By \eqref{dyn} the true ratios have the same limits. A product over one period and an average of the logarithms then give
\begin{equation}\label{period-root}
 \lim_{k\to\infty}\frac{h_{k+p}}{h_k}=\prod_{i=0}^{p-1}\tau_i,\qquad
 \rho_*=\left(\prod_{i=0}^{p-1}\tau_i\right)^{1/p}.
\end{equation}
If $p\psi$ is a multiple of $\pi$, then $L^p$ is scalar and all lines return after $p$ steps. Write $\phi([r])=\phi(r)$, which is independent of the representative.

\begin{theorem}[Persistence of periodic projective dynamics]\label{period}
Suppose Assumption~\ref{ass:standing} holds in dimension two, $L^p=cI$ for an integer $p\ge2$ and a nonzero scalar $c$, and a projective direction $u$ has an $L$-orbit avoiding all real eigenlines of $A$. For initial residual direction sufficiently near $u$ and magnitude sufficiently small, each subsequence $[r_{jp+i}]$ ($0\le i<p$) converges to a line $w_i$, with $w_i=[L^iv]$, where $v$ is any nonzero representative of $w_0$. The limiting rates are $\tau_i=\phi(w_i)>0$. Distinct factors on the original orbit remain distinct in the limit.

\end{theorem}
\begin{proof}
The directional errors over successive $p$-step blocks are summable, so the block-start directions converge. Use angular distance $d$ on the projective circle. Choose a closed arc about $u$ whose first $p$ images (including the arc itself) avoid the zeros of $\phi$. On slightly enlarged arcs $\phi$ still has a positive lower bound. By \eqref{dyn} and normalization, $d([r_{k+1}],[Lr_k])\le C h_k^\nu$ there. The map induced by $L$ is smooth on a compact circle, hence Lipschitz. Starting in the closed arc, the error over any $i\le p$ steps is at most $C_p h_k^\nu$, so for small $h_0$ all intermediate lines stay in the enlarged arcs. Since $L^p=cI$, this gives $d([r_{k+p}],[r_k])\le C_p h_k^\nu$. Start in a smaller arc and take $C_p h_0^\nu/(1-\eta^{p\nu})$ smaller than the gap to the outer boundary. Induction keeps every block start in the closed arc. The successive displacements of $[r_{jp}]$ are summable, so these lines converge to $w_0$. The one-step estimate gives the other limits. Continuity of $\phi$ preserves distinct factors if the arcs are sufficiently small.
\end{proof}

More generally, suppose $\inf_{k\ge K}\theta_{k+1}>0$ on a nonterminating orbit. {\color{black} By \eqref{dyn}, the logarithmic differences between $h_{k+1}/h_k$ and $\theta_{k+1}$ are absolutely summable for $k\ge K$.} Hence $\rho_*$ exists exactly when the geometric means of $\theta_{K+1},\ldots,\theta_n$ converge, and equals their limit. To include the first $K$ terms we also need $\theta_1,\ldots,\theta_K>0$.

\subsection{A nonlinear example with period three}\label{sec:three}
The initial magnitude alone can change the root factor. Take $g(x)=x+\varepsilon(x_1x_2,x_1^2)^T$ and $q(x)=x-Bg(x)$ with $B=\left(\begin{smallmatrix}.2&.4\\0&.8\end{smallmatrix}\right)$. At zero $G=I$, $Q=I-B$ and $A=B$ for all $\varepsilon$.

Here $\|Q\|_2\simeq0.899072$, $A$ is nonnormal ($D\ne0$) and $\psi=\pi/3$. The successive linearized lines have representatives $(1,1)^T,(-4,3)^T,(-6,1)^T$. Their factors $1/\sqrt{50}$, $27/(5\sqrt{37})$ and $5/\sqrt{74}$ have geometric mean $(27/370)^{1/3}\simeq0.417882$.

\begin{figure}[tbp]\centering
\includegraphics[width=.46\linewidth]{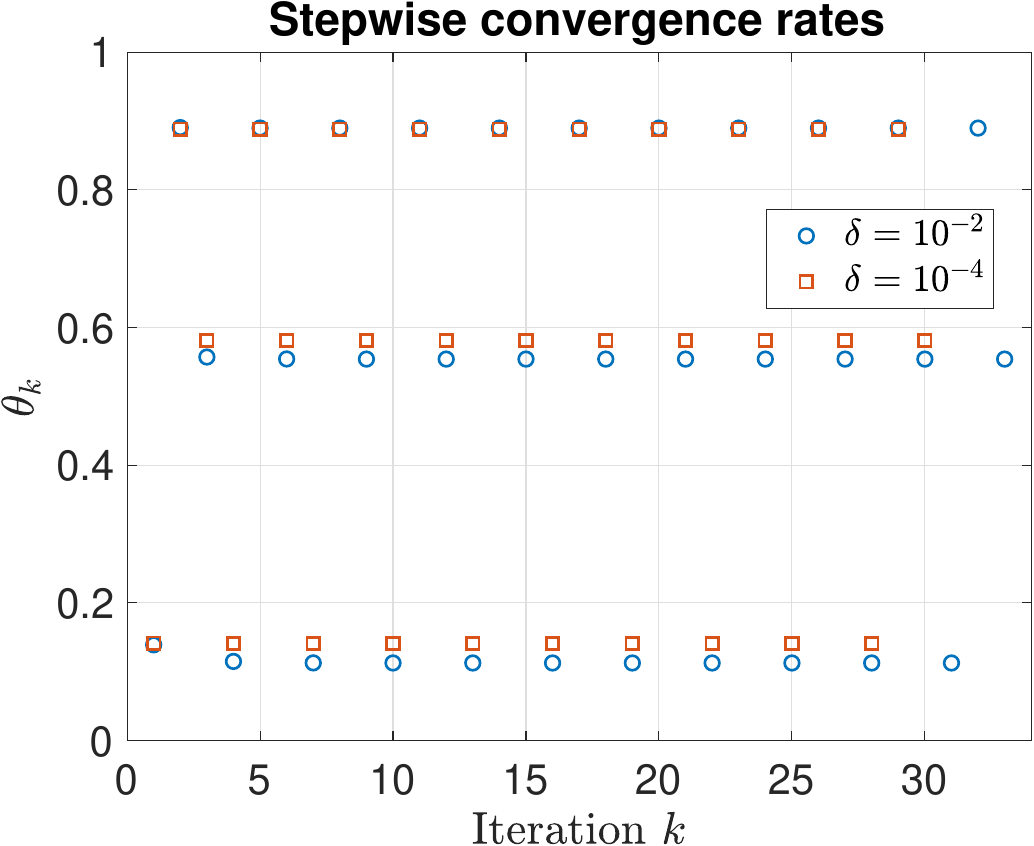}\hfill\includegraphics[width=.46\linewidth]{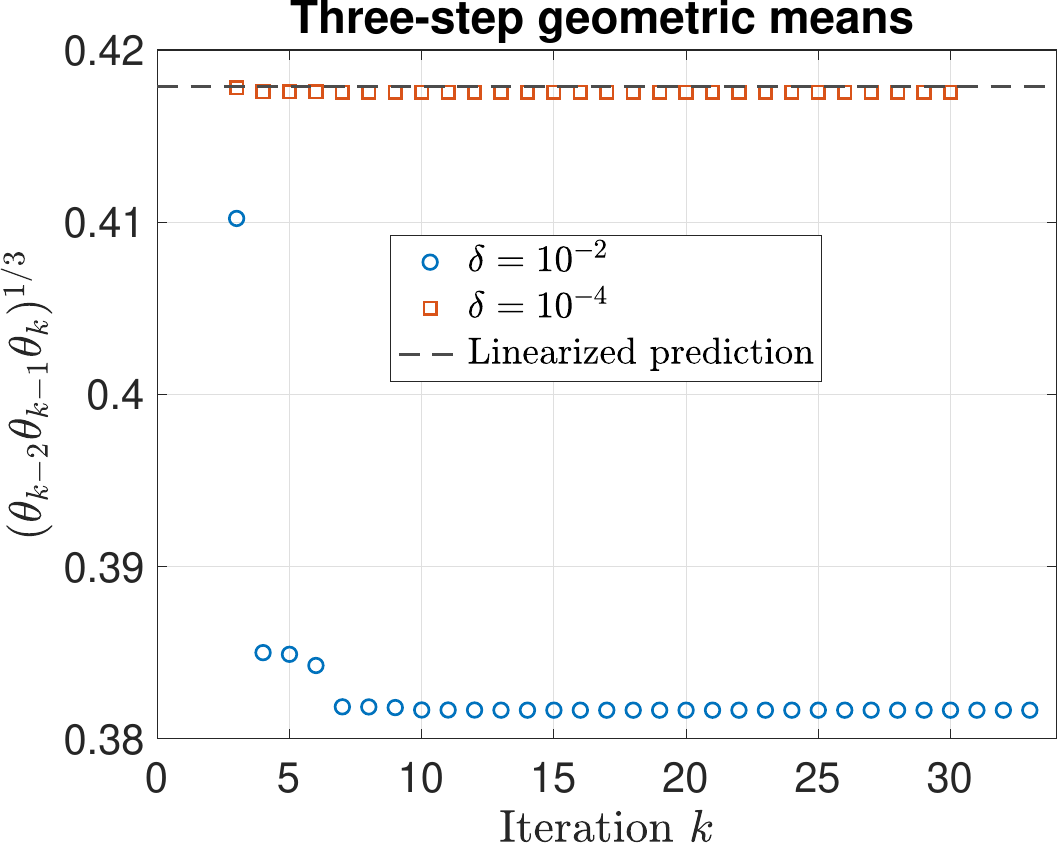}
\caption{Minimized factors (left) and moving three-step geometric means (right) for two initial magnitudes. The dashed line is the linear prediction.}\par\smallskip\begingroup\raggedright\small\noindent\textbf{Alt text:} Two panels compare minimized factors and moving three-step geometric means for two starting magnitudes. The factors approach different three-cycles and the corresponding means approach different levels.\par\endgroup\label{fig:period-main}\end{figure}

Set $\varepsilon=1$ and $x_0=\delta(1,1)^T$ with $\delta>0$. The initial residual $r_0=(1+\delta)x_0$ also has fixed direction. Yet Figure~\ref{fig:period-main} suggests different cycles. The means at steps 58--60 are $0.381648$ for $\delta=10^{-2}$ and $0.417547$ for $\delta=10^{-4}$ (Table~\ref{tab:period}).

\paragraph{Dependence on the initial magnitude}
Near the initial line write $x=s(1,y)^T$. Three steps give smooth coefficients $a_3,b_3$ (\ref{sm:period}) in
\[
 s_+=s\,a_3(y)+O(s^2),\qquad y_+=y+s\,b_3(y)+O(s^2).
\]
Indeed, after division by $s$ the updates are smooth near $(0,1)$ since no linear step terminates, and $F^3((1,y)^T)=a_3(y)(1,y)^T$ because $\psi=\pi/3$ makes $L^3$ scalar. Since $a_3(1)=27/370$, a small rectangle about $(0,1)$ gives $|s_{j+1}|\le q_0|s_j|$ with $q_0<1$ at successive blocks. The total drift in slope is at most $C\delta/(1-q_0)$, keeping the orbit inside. Thus $y_j=1+O(\delta)$ uniformly. Summing the recurrences gives
\[
 \sum_{j\ge0}s_j=\frac{\delta}{1-a_3(1)}+O(\delta^2),\qquad
 y_\infty=1+\frac{b_3(1)\delta}{1-a_3(1)}+O(\delta^2).
\]
As $g'(0)=I$, $h_{3j+3}/h_{3j}\to a_3(y_\infty)$. Using \eqref{period-root} and \ref{sm:period} gives
\[
 \rho_*(\delta)=a_3(y_\infty)^{1/3}=(27/370)^{1/3}-3.3465154245\ldots\,\delta+O(\delta^2).
\]

\subsection{An irrational angle without terminating lines}
For irrational $\psi/\pi$, Weyl equidistribution gives uniform sampling of phases along every rotation orbit. The relevant mean is the geometric phase average
\begin{equation}\label{phaseavg}
 \rb=\rb(A)=\exp\left(\frac1\pi\int_0^\pi\log f(t)\dd t\right),
\end{equation}
with $\rb=0$ if $f\equiv0$. Otherwise the zeros have finite order and $\log f$ is integrable.

\begin{theorem}\label{thm:zero-free}
Suppose Assumption~\ref{ass:standing} holds in the plane, $A$ has no real eigenline and $\psi/\pi$ is irrational. For every sufficiently small $r_0\ne0$, $h_n^{1/n}\to\rb$ with $\rb$ given by \eqref{phaseavg}. Both $\theta_{k+1}$ and $h_{k+1}/h_k$ have accumulation set $f([0,\pi])$.
\end{theorem}
\begin{proof}
Compactness gives $\min f>0$. By \eqref{dyn}, $h_{k+1}/h_k$ stays positive for sufficiently small $h_0$. In the coordinates of \eqref{rotation} the residual phase satisfies $t_{k+1}=t_k+\psi+O(h_k^\nu)$ modulo $\pi$. Since $h_{k+j}\le\eta^j h_k$, summing the angular errors gives $t_k=t_\infty+k\psi+O(h_k^\nu)$ for some phase $t_\infty$. Both factors equal $f(t_k)+O(h_k^\nu)$ by \eqref{dyn}. Equidistribution gives the mean of the continuous $\log f$, hence the root limit. Density gives both accumulation sets.
\end{proof}

\subsection{Computing the phase average}\label{sec:mean}
{\color{black} Direct evaluation of the phase average gives the following formula; the calculation is in Appendix~\ref{app:phase-average}.}
\begin{equation}\label{mean}
 \rb=\frac{1}{1+\sqrt{1-a^2}}
 \begin{cases}
 |b_0|+\sqrt{b_0^2-a^2},& |b_0|>a,\\
 a,& |b_0|\le a .
 \end{cases}
\end{equation}
Thus $\rb$ is continuous even at a double eigenvalue. Since $b_0^2=\kappa^2/(\det S+\kappa^2)$, $|b_0|\le a$ exactly when the discriminant $(s_2-s_1)^2-4\kappa^2$ of the characteristic polynomial of $A$ is nonnegative. For this entire real branch,
\[
 \rb=\frac{\sqrt{s_2/s_1}-1}{\sqrt{s_2/s_1}+1}.
\]
Only the condition number of $S$ enters. At a rational angle with $f\not\equiv0$, $\log\rb$ is the average of the logarithms of the per-step cycle factors over uniform starting phases. An individual orbit samples just one cycle.

\subsection{Continuity of the worst-case factor}
{\color{black} For a rational rotation angle, residual directions follow a periodic cycle, and the worst cycle determines the rate. For an irrational angle, the worst-case factor is the geometric phase average; individual orbits require additional care when terminating directions are present.} We compare the worst-case factor $R=R(A)$ in \eqref{worst} with the geometric phase average $\rb(A)$.
\begin{theorem}[Continuity set of $R$]\label{classification}
On the real strictly coercive $2\times2$ class,
\[
  R\text{ is continuous at }A
 \quad\Longleftrightarrow\quad S\text{ is scalar or }\psi/\pi\notin\IQ.
\]
At these points $R=\rb$. At every other point $R>\rb$. Thus for fixed nonscalar $S$ the discontinuities as a function of $\kappa$ form a countable dense set.
\end{theorem}
{\color{black} Thus the sharp uniform local rate can be discontinuous even though the linearized matrix varies continuously. The result concerns the worst-case uniform rate; it does not assert that every nonlinear orbit attains it.}
For nonscalar $S$ and rational $\psi/\pi$, the slowest cycle gives $R(A)>\rb(A)$. If $A_i\to A$ and the corresponding angles satisfy $\psi_i/\pi\notin\IQ$, then $R(A_i)=\rb(A_i)\to\rb(A)$.
\begin{proof}
If $a=0$, then $f\equiv |b_0|$, including immediate termination for $b_0=0$. Assume henceforth $a>0$. Then $\log f$ is integrable even for a double zero. For irrational rotation use equidistribution of the continuous majorants $\max\{\log f,-L\}$ and let $L\to\infty$. This gives the upper bound $\rb$ on every orbit. The ergodic theorem gives equality almost everywhere. The exact product formula is valid also at a zero, by continuation of the residual by zero.

Suppose $\psi/\pi=m/p$ in lowest terms. Each denominator factor under the square root in \eqref{phase} occurs twice over one period. Define
\[
 D_p(t)=\prod_{j=0}^{p-1}(1+a\cos(2t+2j\psi)),\quad
 N_p(t)=\prod_{j=0}^{p-1}(b_0+a\cos(2t+(2j+1)\psi)).
\]
Every nonterminating orbit repeats its sequence of factors after $p$ steps. By \eqref{product},
\begin{equation}\label{cycle}
 \begin{gathered} C_p(t):=\prod_{j=0}^{p-1} f(t+j\psi)=|N_p(t)|/D_p(t),\\
 R^p=\max_t C_p(t),\quad \frac1\pi\int_0^\pi\log C_p(t)\dd t=p\log\rb .\end{gathered}
\end{equation}
In either product the harmonic $e^{2ipt}$ comes only from taking the positive exponential in each cosine. Its coefficient therefore has modulus $(a/2)^p$. If $C_p$ were constant, it would be positive by \eqref{cycle} and $N_p$ would have constant sign. Comparing these Fourier coefficients in $N_p=\pm C_pD_p$ would give $C_p=1$, contradicting $f\le\sqrt{1-c_A^2/C_A^2}<1$. Thus $C_p$ is nonconstant, so \eqref{cycle} gives $R^p=\max C_p>\rb^p$.

Where $R=\rb$, continuity follows by upper semicontinuity of $R$ and the continuous lower bound $\rb$. Where $R>\rb$, approach through irrational angles by varying $\kappa$. Then $R$ tends to $\rb(A)<R(A)$. Finally $\kappa\mapsto\psi$ maps $\R$ homeomorphically onto $(0,\pi)$.
\end{proof}

Table~\ref{tab:planar} summarizes the linear alternatives. By Theorem~\ref{uniform}, the last column also gives $R_{\mathrm{loc}}(T)$ for the nonlinear iteration, without assuming invariance of eigenlines.
\begin{table}[tbp]
\centering
\caption{Planar GMRES(1). The last three rows assume $a>0$. For rational $\psi/\pi$, $p$ is its reduced denominator. Terminating orbits have root factor zero.}\label{tab:planar}
\begin{tabular}{@{}llll@{}}\toprule
Condition & $\psi/\pi$ & Orbit root factor & $R(A)$\\\midrule
Scalar $S$ ($a=0$) & any & $|b_0|$ for all & $|b_0|$\\
Nonreal pair ($|b_0|>a$) & irrational & $\rb$ for all & $\rb$\\
Real spectrum ($|b_0|\le a$) & irrational & $\rb$ almost everywhere & $\rb$\\
Either spectrum & rational & $C_p(t)^{1/p}$ & $\max_t C_p(t)^{1/p}>\rb$\\\bottomrule
\end{tabular}
\end{table}

\subsection{The value at a rational angle}\label{sec:rational}
Let $T_p$ be the Chebyshev polynomial defined by $T_p(\cos u)=\cos(pu)$. For $a>0$ and $\psi/\pi=m/p$ in lowest terms we obtain
\begin{equation}\label{cheb}
  \displaystyle R^p=
 \max_{\sigma\in\{-1,1\}}\frac{|T_p(b_0/a)-(-1)^m\sigma|}{T_p(1/a)-\sigma}.
\end{equation}
To evaluate the products in \eqref{cycle}, match roots and leading coefficients in
\[
 \prod_{j=0}^{p-1}(x+a\cos(u+2\pi j/p))=
 2(a/2)^p[T_p(x/a)-(-1)^p\cos(pu)] .
\]
Continuity covers repeated roots. Coprimality permutes the factors. The extra shift in $N_p$ gives $\cos(2pt+p\psi)=(-1)^m\cos(2pt)$. Thus $C_p(t)$ is the quotient in \eqref{cheb} evaluated at $\sigma=(-1)^p\cos(2pt)$.
Since $T_p(1/a)>1$, the signed quotient is a monotone fractional linear function on $[-1,1]$. Its absolute value attains its maximum at an endpoint, proving \eqref{cheb}.
For $p=2$ this gives $R=a$ at a nonscalar symmetric positive definite matrix. If $A_i\to A$ with $\psi_i\ne\psi$, then $R(A_i)\to\rb(A)$. Indeed, on any rational subsequence the reduced denominators tend to infinity. Write $f_i$ for \eqref{phase} at $A_i$. For fixed $L$, $\log\max(f_i,e^{-L})$ converges uniformly to the corresponding continuous truncation for $A$. Each cycle samples an equally spaced grid, so the truncated averages converge to that integral mean uniformly in the starting phase. Truncation bounds even the maximizing cycle from above. Let $L\to\infty$ and exponentiate. Theorem~\ref{classification} gives the lower bound and covers irrational angles. See \ref{sm:bounds} for a quantitative bound.

\subsection{What a finite history can miss}\label{sec:transient}
{\color{black} For the family below, an arbitrarily small skew perturbation changes the sharp asymptotic factor from $3/5$ to $1/3$, yet finite histories can remain close to the unperturbed behavior for many steps. We quantify this delay and its effect on the constant in a uniform local bound.}

Let $A_i\to A$ with angles $\psi_i\ne\psi$. If $R$ is discontinuous at $A$, then
\begin{equation}\label{noncomm}
 \lim_{i\to\infty}\lim_{n\to\infty}R_n(A_i)=\rb(A)
 \ <\ R(A)=\lim_{n\to\infty}\lim_{i\to\infty}R_n(A_i).
\end{equation}
On the left apply Theorem~\ref{uniform} and then Section~\ref{sec:rational}. On the right use continuity of each $R_n$ first. To compare the two time scales, fix a nonscalar symmetric positive definite $S$ in the plane and set
\[
 A_j=S+\frac{\sqrt{\det S}}{2j}J\quad(j\ge1),\qquad
 a=\frac{s_2-s_1}{s_2+s_1},\qquad r_*=\rb(S)=\frac{a}{1+\sqrt{1-a^2}}<a .
\]
Write $f_j,f_S$ for \eqref{phase} at $A_j,S$. For integer $j$, \eqref{rotation} gives $\psi_j=\pi/2+\Delta_j$ with $\Delta_j=\arctan(1/(2j))$. Since $2\cos(2\psi_j)=-2+4/(4j^2+1)$ is rational and nonintegral, $\psi_j/\pi$ is irrational. For all large $j$, $|\cos\psi_j|=(4j^2+1)^{-1/2}<a$, so \eqref{mean} and Theorem~\ref{classification} give $R(A_j)=r_*$. Yet $R_n(S)=R(S)=a$ for every $n\ge1$, since $f_S$ attains its maximum $a$ at $\pi/4$ and has period $\pi/2$.

\begin{figure}[tbp]\centering\includegraphics[width=.60\linewidth]{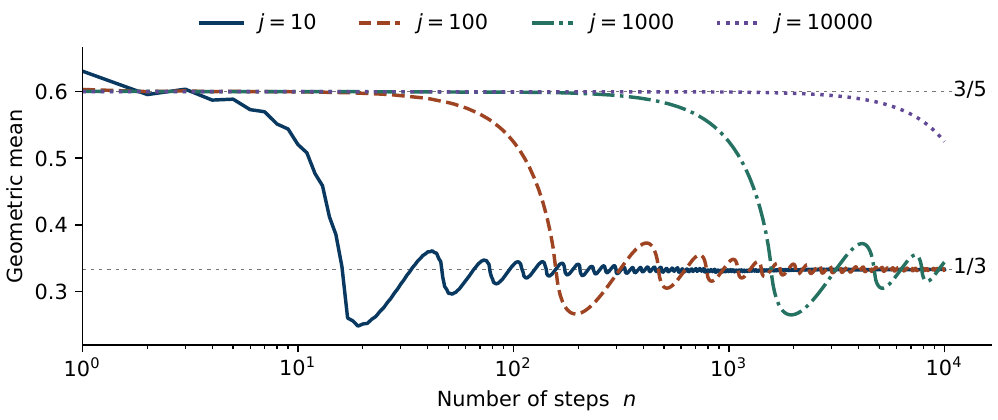}
\caption{For $S=\tfrac14\diag(1,4)$ each curve gives $\|F_{A_j}^n(v_0)\|_2^{1/n}$ at $v_0=(2,1)^T/\sqrt5$, a lower bound for $R_n(A_j)$. It can fall below $R(A_j)=1/3$. The upper guide is $R(S)=3/5$.}\par\smallskip\begingroup\raggedright\small\noindent\textbf{Alt text:} Geometric means versus number of steps on a logarithmic horizontal axis for four perturbation sizes. Each curve remains near 0.6 before dropping toward 1/3; smaller perturbations delay the drop.\par\endgroup\label{fig:finite-main}\end{figure}

For $S=\tfrac14\diag(1,4)$ the factor drops from $3/5$ to $1/3$. Even at $n=j=10^4$ the fixed direction in Figure~\ref{fig:finite-main} gives a factor above $0.52$. To quantify the delay, we maximize over directions at each horizon $n$.

Modulo the period of $f_S$ the phase advances by $\Delta_j$ per step. One circuit takes $N_j=\lceil\pi/(2\Delta_j)\rceil\sim\pi j$ steps. The drift also controls the cost of a local bound.

For a residual update $T_j$ under Assumption~\ref{ass:standing} with $A=A_j$, fix $r_*<\gamma<a$. For large $j$ let $C_j(\gamma)$ be the infimum of $C$ such that $\|T_j^n(r)\|_2\le C\gamma^n\|r\|_2$ for all $n\ge0$ on a ball about zero of radius $h_{\mathrm{loc}}(j,\gamma,C)>0$.

\begin{samepage}
\begin{theorem}[Transient time scale]\label{thm:transient}
Let $n_j$ be positive integers with $n_j/j\to\tau$. Then $R_{n_j}(A_j)$ tends to $a$ for $\tau=0$ and to $r_*$ for $\tau=\infty$. For $0<\tau<\infty$,
\begin{equation}\label{drift}
 \lim_{j\to\infty}\log R_{n_j}(A_j)=\max_t\frac{2}{\tau}\int_t^{t+\tau/2}\log f_S(u)\dd u .
\end{equation}
In particular $R_{N_j}(A_j)\to r_*$. For each fixed $r_*<\gamma<a$,
\begin{equation}\label{cost}
 \log C_j(\gamma)=j\,c(\gamma)+O_{S,\gamma}(1),\quad
 c(\gamma)=2\int_0^{\pi/2}\log\max\{1,f_S(u)/\gamma\}\dd u>0 .
\end{equation}
\end{theorem}
\end{samepage}
\begin{proof}
Write $n=n_j$ and keep $S$ fixed. The denominator in \eqref{phase} is at least $1-a$, so $f_j=f_S+O(1/j)$ uniformly. By periodicity $f_S(t+k\psi_j)=f_S(t+k\Delta_j)$. For $n_j=o(j)$ each factor in \eqref{product} is therefore $f_S(t)+o(1)$ uniformly in $t$ and $k<n_j$. The upper bound $a+o(1)$ follows, and $t=\pi/4$ gives the matching lower bound.

Suppose $0<\tau<\infty$. By \eqref{product}, $\log R_n(A_j)=\max_t\mathcal A_j(t)$, where $\mathcal A_j(t)=n^{-1}\sum_{k=0}^{n-1}\log f_j(t+k\psi_j)$ with $\log0=-\infty$. Write $\mathcal A(t)$ for the interval average in \eqref{drift}. A single zero can make $\mathcal A_j(t)=-\infty$, so we first seek only an upper bound.

Fix $L>0$ and replace $\log x$ in both averages by $\log\max(x,e^{-L})$. Replacing $f_j$ by $f_S$ now costs $O_L(1/j)$. Since $n\Delta_j\to\tau/2$, the shifted Riemann sums converge to the truncated integral average uniformly in $t$ by uniform continuity. As $L\to\infty$ the truncated integrals converge uniformly to $\mathcal A$, since each interval meets a bounded number of periods and $\log f_S$ is integrable. Thus $\mathcal A$ is continuous and $\limsup_j\sup_t(\mathcal A_j-\mathcal A)\le0$ since truncation increases each sum.

For large $j$ both averages have mean $\log r_*$ on $[0,\pi]$ by \eqref{mean} and translation invariance. Thus with $\mathcal D_j=\mathcal A_j-\mathcal A$ and $y_+=\max(y,0)$,
\[
 \|\mathcal D_j\|_{L^1(0,\pi)}=2\int_0^\pi (\mathcal D_j)_+\dd t
 \le 2\pi\big(\sup_t\mathcal D_j(t)\big)_+\longrightarrow0.
\]
If $\max\mathcal A_j\le\max\mathcal A-\epsilon$ along a subsequence for some $\epsilon>0$, continuity of $\mathcal A$ gives $\mathcal A-\mathcal A_j\ge\epsilon/2$ on a fixed arc of positive length, a contradiction. This proves \eqref{drift}.

At $\tau=\pi$ a full period gives $R_{N_j}(A_j)\to r_*$. For $n/j\to\infty$ take $q=\lfloor n/N_j\rfloor$ full blocks. By \eqref{rate-identity} and nonexpansion,
$r_*\le R_n(A_j)\le R_{N_j}(A_j)^{qN_j/n}\to r_*$.

Now $R_{N_j}(A_j)<\gamma$ for large $j$. With $M_0=1$ we claim
\[
 C_j(\gamma)=\max_{0\le n<N_j}M_n(A_j)/\gamma^n.
\]
Fix such a $j$ throughout this argument. Scaling $r=\varepsilon v$ and letting $\varepsilon\downarrow0$ in \eqref{iterate} gives the lower bound. For any larger constant, \eqref{iterate} gives all $N_j$ estimates on a common small ball. Shrink it so that $\|T_j^{N_j}(r)\|_2\le\gamma^{N_j}\|r\|_2$. Full blocks return to the ball, so only the remainder needs the constant. Taking the infimum proves the claim without any uniformity in the block length.

By \eqref{product}, $\log C_j(\gamma)$ is the maximum of $\sum_{k=0}^{n-1}\log(f_j(t+k\psi_j)/\gamma)$ over $t$ and $0\le n<N_j$. At a maximizing phase $t$, retain the positive parts and extend the sum to $N_j$ terms. Setting $w(u)=\log\max\{1,f_S(u)/\gamma\}$ gives
\[
 \log C_j(\gamma)\le\sum_{k=0}^{N_j-1}w(t+k\Delta_j)+O_\gamma(1)
 =\Delta_j^{-1}\int_0^{\pi/2}w(u)\dd u+O_\gamma(1).
\]
Indeed, $x\mapsto\log\max\{1,x/\gamma\}$ is Lipschitz, giving $O_\gamma(1/j)$ error per term. Also $w$ is Lipschitz and $0\le N_j\Delta_j-\pi/2<\Delta_j$, giving bounded total quadrature error.

Conversely, \eqref{phase} gives $f_S(u)=a|\sin2u|/\sqrt{1-a^2\cos^22u}$. Thus $f_S>\gamma$ on a single interval $(u_1,u_2)$ per period. Take $t=u_1$ and $n=\lfloor(u_2-u_1)/\Delta_j\rfloor<N_j$. On this block $\log(f_j(t+k\psi_j)/\gamma)=w(t+k\Delta_j)+O_\gamma(1/j)$ since $f_S\ge\gamma$ there. The integration interval misses at most one mesh width of the support of $w$, giving the matching lower bound. Now $\Delta_j^{-1}=2j+O(1/j)$ proves \eqref{cost}.
\end{proof}

{\color{black} Theorem~\ref{thm:transient} shows that the transition occurs on a time scale proportional to $j$ and that the infimum of admissible constants at an intermediate rate grows exponentially in $j$. Appendix~\ref{app:transient-horizon} gives the maximizing horizon and additional numerical values.}

\section{Problems for which the asymptotic root convergence factor does not exist}\label{sec:exception}

{\color{black} Although the irregular behavior below occurs on exceptional sets of initial directions in our examples, it shows that geometric convergence alone does not guarantee an asymptotic root convergence factor.}

The NGMRES factors in the Picard experiments of He and Rebholz \citeyearpar{hr26,hr26b} for Navier--Stokes flow vary without obvious periodicity. We now show that even for a smooth local contraction, the geometric mean of the ratios need not converge.

Irrational rotation averages every continuous function correctly on every orbit. Here $\log f$ is unbounded near terminating phases. Integrability still gives the correct average almost everywhere, but exceptionally close visits can change it on other orbits. We use angular Lebesgue measure. A $G_\delta$ set is a countable intersection of open sets. A window of length $p$ uses $p$ consecutive factors.

\begin{theorem}\label{counter}
In $\R^2$ set $g(x)=x$, $q(x)=x-(1+\varepsilon\|x\|^2)Ax$ for $\varepsilon>0$ and
\[
 A=\begin{pmatrix}\frac15&\frac3{10}\\0&\frac45\end{pmatrix}.
\]

Then $g$ and $q$ are smooth, $q$ is locally contractive at the common solution $0$, and depth-one NGMRES converges geometrically. For a dense $G_\delta$ set of initial lines of measure zero and any nonzero initial norm,
\[
\liminf_{n\to\infty}\left(\prod_{k=1}^n\theta_k\right)^{1/n}=0, \ \ \  \limsup_{n\to\infty}\left(\prod_{k=1}^n\theta_k\right)^{1/n}=e^\ell\in(0,1),
\]

where $\ell=\pi^{-1}\int_0^\pi\log f(t)\,dt$ and $f$ is defined as in \eqref{phase}. For almost every initial direction the cumulative geometric mean instead converges to $e^\ell$. For every direction that does not terminate finitely, no fixed-window geometric mean converges.

\end{theorem}
\begin{proof}
\begingroup\color{black}
The symmetric part of $A$ is positive definite, and $\|I-A\|_2^2\le\|I-A\|_F^2=0.77<1$, so $q$ is locally contractive. The scalar multiplier cancels in \eqref{angle-step}, giving
\[
 \alpha_{k+1}=\frac{b(x_k)}{1+\varepsilon\|x_k\|^2},\qquad x_{k+1}=F(x_k),\qquad \theta_{k+1}=\|x_{k+1}\|/\|x_k\|.
\]
Coercivity gives geometric decay. Section~\ref{sec:rotation} gives $2\cos\psi=3/4$. If $\psi/\pi$ were rational, $e^{i\psi}$ and its inverse would be roots of unity, so their sum $2\cos\psi$ would be an algebraic integer. The rational noninteger $3/4$ is not one; hence $\psi/\pi$ is irrational. The distinct real eigenvalues give two simple zeros of $f$ modulo $\pi$; thus $\log f$ is integrable and $-\infty<\ell<0$.

Set $S_n(t)=n^{-1}\sum_{j=0}^{n-1}\log f(t+j\psi)$, with $\log0=-\infty$. The ergodic theorem gives $S_n(t)\to\ell$ almost everywhere. For positive integers $m,N$, the open sets
\[
 \bigcup_{n\ge N}\{S_n<-m\},\qquad \bigcup_{n\ge N}\{S_n>\ell-1/m\}
\]
are dense: the first contains the backward orbit of a zero, and the second has full measure. Their intersection over $m,N$, after removal of the countably many terminating phases, is a dense $G_\delta$ by Baire's theorem. On it, $\liminf S_n=-\infty$ and $\limsup S_n\ge\ell$; averaging $\max\{\log f,-m\}$ and letting $m\to\infty$ gives the reverse upper bound. Almost-everywhere convergence makes the exceptional set null. Finally, any fixed-window geometric mean is a continuous function of phase with finitely many zeros and a positive maximum; a dense orbit samples both zero and the maximum arbitrarily closely.
\endgroup
\end{proof}

\begin{corollary}
There exists a real nonsymmetric coercive $2\times2$ matrix for which GMRES(1) converges Q-linearly but the ordinary limit $\lim_{k\to\infty}\|r_k\|^{1/k}$ does not exist for a dense $G_\delta$ set of initial residual directions. For almost every initial residual direction the limit exists and is strictly positive.
\end{corollary}
\begin{proof}
The matrix of Theorem~\ref{counter} is invertible, so any initial residual is possible. Its GMRES(1) update is exactly $r_{k+1}=F(r_k)$, as in that theorem.
\end{proof}

Here \eqref{mean} gives $e^\ell=\rb=15/(\sqrt5(10+\sqrt{55}))\simeq0.385170$. The exceptional directions are dense, yet a uniformly random start misses them almost surely.

In Theorem~\ref{counter} the nonlinear multiplier cancels in the minimization. To show that the root limit can also fail without this cancellation, we need an error small \emph{relative} to the predicted step, even near termination.
\subsection{Nonlinear iterations preserving the terminating lines}\label{sec:cubic}
For a real $2\times2$ matrix $A$ with distinct real eigenvalues, put $p(x)=\det[\,x\;\;Ax\,]$ and take
\begin{equation}\label{eq:cubic}
 g(x)=x+p(x)\mathcal C(x).
\end{equation}
Here and below smooth means $C^\infty$, and $\mathcal C$ is a smooth vector field. These are exactly the smooth residuals equal to $x$ on both eigenlines. Indeed, let $x=y_1e_1+y_2e_2$ in an eigenbasis with $Ae_i=\lambda_i e_i$. Each component of $g(x)-x$ vanishes on both axes, so two applications of Hadamard's lemma give $g(x)-x=y_1y_2 \mathcal B(y)$ with $\mathcal B$ smooth. Taking the determinant of the columns $x,Ax$ gives $p(x)=(\lambda_2-\lambda_1)\det[\,e_1\ e_2\,]y_1y_2$.

\begin{theorem}\label{thm:cubic}
Let $A$ be a real $2\times2$ matrix with $S\succ0$, two distinct real eigenvalues and $\psi/\pi$ irrational. Take $g$ as in \eqref{eq:cubic}. Assume $q$ is smooth near zero, fixes zero, satisfies $q'(0)=I-A$ and preserves each eigenline locally.
\par\noindent\textup{(a)} The true residuals decay geometrically for all sufficiently small initial states.
\par For \textup{(b)}--\textup{(d)}, fix either the state norm $\|x_0\|$ or the residual norm $h_0$ at a sufficiently small $\delta>0$ and vary the corresponding direction on the unit circle.
\par\noindent\textup{(b)} For almost every direction, $h_n^{1/n}\to\rb$ as given in \eqref{mean}.
\par\noindent\textup{(c)} On a dense $G_\delta$ set of nonterminating directions of measure zero,
\[
 \liminf_{n\to\infty}h_n^{1/n}=0,\qquad \limsup_{n\to\infty}h_n^{1/n}=\bar\rho .
\]
Parts \textup{(b)} and \textup{(c)} also hold for $(\prod_{k=1}^n\theta_k)^{1/n}$.
\par\noindent\textup{(d)} On every nonterminating orbit at this norm, for each continuous $\zeta:[0,1]\to\R$,
\begin{equation}\label{eq:frequency}
 \lim_{n\to\infty}\frac1n\sum_{k=1}^n \zeta(\theta_k)
 =\frac1\pi\int_0^\pi \zeta(f(t))\,dt .
\end{equation}
The same limit holds with $\theta_k$ replaced by $h_k/h_{k-1}$. For either sequence, moving geometric means over any fixed window have zero lower limit and positive upper limit.
\end{theorem}

\paragraph{Why these hypotheses?}
{\color{black} On either eigenline, $g$ fixes $x$ and $q(x)$; these points are distinct near zero, so the optimizer sends both state and residual to zero. The common zeros yield relative accuracy even near termination. The hypotheses include $q(x)=x-Ag(x)$ and the map in Theorem~\ref{counter}; a nonzero constant $\mathcal C$ gives a quadratic perturbation.}
\par For the matrix in Theorem~\ref{counter}, $p(x)=3x_2(2x_1-x_2)/10$. Take $g(x)=(1+p(x))x$ and $q(x)=(I-A)x$. At $x=(0.1,0.1)^T$ the nonlinear coefficient is $1.459269$, whereas $b(x)=1.460674$. Figure~\ref{fig:near-hit} shows how one close visit to an eigenline depresses the cumulative geometric mean for hundreds of steps.
\subsection{Proof of Theorem~\ref{thm:cubic} and limiting phase dynamics}\label{app:cubic}

The proof has four steps. We first control the error relative to the predicted step, even near termination. Summing the phase errors gives a $C^1$ change of initial phase. We use it to find the root factors and then the limiting distribution of individual reductions.

We track the state because its terminating lines are known. Opposite states need not have opposite images, so we measure phase in turns on $\T=\R/\mathbb Z$ with circular distance $\dist$. Write $x_k=s_kW(u_k)$ with $u_0=t$ and $s_0>0$. A signed radius absorbs sign changes of the multiplier. The two eigenlines give four zeros.
\[
\begin{array}{ll}
 W(u)=\widehat v(2\pi u),\quad \Omega=\psi/(2\pi) &\text{unit vector and rotation in turns},\\
 m_0(u)=m(2\pi u),\quad f_0=|m_0| &\text{signed and unsigned factors},\\
 u_k=\Phi_k(t),\quad \Phi_0(t)=t &\text{phase continued past termination},\\
 Z=\{u\in\T:m_0(u)=0\},\quad \dist(u_k,Z)&\text{zeros and distance to them}.
\end{array}
\]
Fix the initial norm $\delta$ as in the theorem. For nonnegative quantities $X,Y$, write $X\gtrsim Y$ if $X\ge cY$ for some constant $c>0$, and $X\asymp Y$ if both $X\gtrsim Y$ and $Y\gtrsim X$.

\paragraph{Step 1. Relative error near termination}
In one step write $r=g(x)$, $d=g(x)-g(q(x))$, and denote the minimizing coefficient by $\alpha$. Since $g'(0)=I$ and $q'(0)=I-A$, the quotients $r/s,d/s,(q(x)-x)/s$ extend smoothly to $s=0$, with values $W(u),AW(u),-AW(u)$. Coercivity bounds $\|AW(u)\|$ away from zero. Consequently $\alpha=(r/s,d/s)/\|d/s\|^2$ extends smoothly as well. At $s=0$ the normalized next state $x_+/s$ and the normalized affine residual $(r-\alpha d)/s$ both equal $m_0(u)W(u+\Omega)$.

{\color{black} Both normalized quantities vanish at each $z\in Z$. Since $m_0$ has simple zeros, factoring $u-z$ from numerator and denominator shows that division by $m_0$ is smooth. Each quotient is $W(u+\Omega)+O(|s|)$ uniformly, also in its first angular derivative. Hence}
\begin{equation}\label{relative}
 \|x_+-F(x)\|\le C|s|\,\|F(x)\|.
\end{equation}
{\color{black} Unlike the additive error in \eqref{dyn}, this estimate remains relative near a tiny step. For $\mathcal C(x)=x$, $q(x)=(I-A)x$, oddness improves $O(|s|)$ to $O(s^2)$.}

The quotient $x_+/(s m_0(u))$ stays away from zero. At $s=0$ its length is one and its phase is $u+\Omega$. Thus for smooth functions $U,V$ on a strip about $s=0$,
\begin{equation}\label{polar}
 \begin{aligned}
 u_{k+1}&=u_k+\Omega+s_k U(u_k,s_k)\pmod1,\\
 s_{k+1}&=s_k m_0(u_k)(1+s_k V(u_k,s_k)).
 \end{aligned}
\end{equation}
Here $1+s_k V>0$ on a sufficiently narrow strip, so $m_0(u_k)$ controls the sign change. This also defines phases after termination, with the subsequent states zero. Since $\max f_0<1$, shrink the strip so $|\partial_s s_+|\le\eta<1$. By simplicity, $f_0(u)\asymp\dist(u,Z)$. Summing the angular errors \emph{starting at step $k$} gives, for all $i\ge0$,
\begin{equation}\label{restart}
 \begin{gathered}
 |s_{k+i}|\le\eta^i|s_k|,\qquad |s_{k+1}|\le C|s_k|\dist(u_k,Z),\\
 \dist(u_{k+i},u_k+i\Omega)\le C|s_k|.
 \end{gathered}
\end{equation}
Since $h_k=|s_k|(1+O(|s_k|))$, the two smooth quotients above give both $h_{k+1}/h_k$ and $\theta_{k+1}$ as $f_0(u_k)(1+O(|s_k|))$. Thus even a very small nonzero factor incurs only $O(|s_k|)$ error in its logarithm. Summing along a nonterminating orbit gives
\begin{equation}\label{logs}
 \log(h_N/h_0)=\sum_{k=1}^N\log\theta_k+O(1)
 =\sum_{k=0}^{N-1}\log f_0(u_k)+O(1).
\end{equation}

\paragraph{Step 2. The limiting phase map}
The nonlinear drift in phase changes the effective starting angle. Subtract the rigid rotation in \eqref{polar}. In real lifts starting at $\Phi_0(t)=t$, the accumulated drift converges absolutely, giving
\[
 \beta(t)=\lim_{k\to\infty}(\Phi_k(t)-k\Omega)=t+\sum_{j\ge0}s_jU(u_j,s_j).
\]
For either choice of initial norm, $\Phi_k$ and $\beta$ induce $C^1$ circle diffeomorphisms with
\begin{equation}\label{lift}
 1/2\le \Phi_k'(t)\le2,\qquad \Phi_k(t)=\beta(t)+k\Omega+O(\delta\eta^k)\pmod1 .
\end{equation}
{\color{black} The tail bound follows from \eqref{restart}. For $\|x_0\|=\delta$ take $s_0=\delta$; for $h_0=\delta$, the implicit function theorem gives $s_0=\delta+O(\delta^2)$ in $C^1$. The corresponding residual direction is $C^1$-close to $W$ and hence is a circle diffeomorphism. Set $L_k^s=\|\partial_t s_k\|_\infty$ and $L_k^u=\|\Phi_k'\|_\infty$. Differentiating \eqref{polar} yields
\[
 L_{k+1}^s\le\eta L_k^s+C\delta\eta^k L_k^u,\qquad
 \|\Phi_{k+1}'-\Phi_k'\|_\infty\le C(L_k^s+\delta\eta^k L_k^u).
\]
Summing these bounds and absorbing $C\delta\max_{k\le N}L_k^u$ for small $\delta$ gives $\sum_k\|\Phi_{k+1}'-\Phi_k'\|_\infty=O(\delta)$. Thus the derivatives converge uniformly and stay within $O(\delta)$ of one, proving \eqref{lift}. These circle diffeomorphisms preserve null sets and dense $G_\delta$ sets.}

\paragraph{Step 3. Typical and exceptional directions}
Exponential accuracy in phase need not give accuracy in $\log f_0$ near a zero. Write $u_\infty=\beta(t)$ and choose $0<\epsilon<-\log\eta$. The arcs of radius $e^{-\epsilon k}$ about $Z-k\Omega$ have summable lengths. By Borel--Cantelli, $\dist(u_\infty+k\Omega,Z)>e^{-\epsilon k}$ eventually for almost every $u_\infty$. The phase error in \eqref{lift} is smaller still. Simplicity of the zeros gives
\[
 \log f_0(u_k)-\log f_0(u_\infty+k\Omega)=O(\delta(\eta e^\epsilon)^k)
\]
eventually for those phases. Birkhoff's theorem applied to the integrable $\log f_0$ gives the mean $\log\rb$ almost everywhere. Each $\Phi_k$ is invertible, so only countably many phases terminate. Thus \eqref{logs} gives the root limit almost everywhere. For every nonterminating orbit the continuous upper truncations $\max\{\log f_0,-L\}$ have their circle means along $u_k$, by \eqref{lift} and equidistribution. Letting $L\to\infty$ gives $\rho_+\le\rb$.

{\color{black} Terminating directions are dense: for any open arc $I$, a closed subarc of $\beta(I)$ contains $z-k\Omega$ for arbitrarily large $k$, and \eqref{lift} then gives $z\in\Phi_k(I)$ for sufficiently large such $k$. By zero continuation, $h_n$ is continuous. For integers $j,N\ge1$, the sets
\[
 \bigcup_{n\ge N}\{t:h_n(t)^{1/n}<1/j\},\qquad
 \bigcup_{n\ge N}\{t:h_n(t)^{1/n}>\rb-1/j\}
\]
are open and dense by termination and almost-everywhere convergence. Intersecting over $j,N$ and removing the countably many terminating phases gives, by Baire's theorem and the upper bound, the claimed limits on a dense $G_\delta$ of measure zero. Equation \eqref{logs} transfers them to the minimized factors.}
\paragraph{Step 4. Limiting distribution and fixed windows}
Both one-step ratios differ from $f_0(u_\infty+k\Omega)$ by a quantity tending to zero. Uniform continuity of $\zeta$ proves \eqref{eq:frequency} by equidistribution. For any fixed length $p$ the accumulation set of either moving geometric mean is the range of $u\mapsto(\prod_{j=0}^{p-1} f_0(u+j\Omega))^{1/p}$. Its minimum is zero and its maximum positive since it has only finitely many zeros. This proves Theorem~\ref{thm:cubic}.

\begin{corollary}\label{cor:embedding}
In every dimension $d\ge2$ there is a smooth equation with a locally contractive Richardson iteration for which the true residuals of depth-one NGMRES converge geometrically, yet $h_n^{1/n}$ has lower limit zero and positive upper limit for initial states arbitrarily close to the root. Such directions contain a dense $G_\delta$ set of measure zero on every sufficiently small circle in an invariant plane.
\end{corollary}
\begin{proof}
Use $A$ from Theorem~\ref{counter} with $g_2(u)=(1+p(u))u$ and $q_2(u)=u-Ag_2(u)$. Theorem~\ref{thm:cubic} applies and $\|I-A\|_2<1$. In higher dimensions put $\widetilde g(u,z)=(g_2(u),z)$ for $z\in\R^{d-2}$. Richardson iteration with $\diag(A,I_{d-2})$ gives $\widetilde q(u,z)=(q_2(u),0)$. The block linearization is coercive and $\|\widetilde q'(0)\|_2<1$, so section~\ref{sec:decay} gives local geometric decay. On $z=0$ the planar iteration is unchanged, so Theorem~\ref{thm:cubic}(c) applies.
\end{proof}

\subsection{Prescribing the lower root factor}\label{sec:prescribe}
The lower and upper root factors can be \emph{positive and distinct}. A visit at distance $\asymp e^{-cn}$ from a simple zero at step $n$ for $c>0$ costs about $cn/N$ in the mean logarithm at time $N>n$. We need repeated visits with time for recovery in between. We choose a quadratic irrational rotation number to separate returns and set $b_0/a=1/2$ so that the zeros are separated by a rational multiple of $\pi$. Write $\Acc$ for the set of subsequential limits.
\begin{theorem}[One system, a continuum of lower factors]\label{spectrum}
Choose
\begin{equation}\label{ex}
 \begin{gathered}\psi=\pi(\sqrt2-1),\quad a=2\cos\psi,\\
 S=\diag(1-a,1+a),\quad \kappa=-\sqrt{1-a^2}\cot\psi,\quad A=S+\kappa J.\end{gathered}
\end{equation}
Take the polynomial problem
\begin{equation}\label{example}
 g(x)=(1+p(x))x,\qquad q(x)=x-Ag(x).
\end{equation}
The conclusions below hold for \eqref{example} and, more generally, for any $g,q$ satisfying the hypotheses of Theorem~\ref{thm:cubic} for this $A$. Fix either $\N{x_0}=\delta$ or $h_0=\delta$ for any sufficiently small $\delta>0$. For every $0<\rho_0<\rb$ there are uncountably many nonterminating initial directions in every open arc with
\begin{equation}\label{spec}
  \displaystyle
 \Acc\big(h_N^{1/N}\big)=
 \Acc\left(\left(\prod_{k=1}^N\theta_k\right)^{1/N}\right)
 =[\rho_0,\rb],\qquad \rb=\frac{a}{1+\sqrt{1-a^2}}.
\end{equation}
The same interval formula holds with $\rho_0=\rb$ for almost every direction, and with $\rho_0=0$ on a dense $G_\delta$ set of measure zero. Every nonterminating orbit with $\rho_->0$ has $\rho_+=\rb$. For either fixed initial norm, the full set on which $h_N^{1/N}$ fails to converge to $\rb$ has Hausdorff dimension zero.
\end{theorem}

Since $1/3<\sqrt2-1<1/2$, we have $0<a<1$ and $S\succ0$. In \eqref{phase}, $b_0=a/2$ gives two simple zeros separated by $\pi/3$, hence two distinct real eigenlines. Appendix~\ref{app:construct} uses this spacing to bound return times.
{\color{black} The singular values of $I-A$ are $|a\pm\kappa|$; the bounds $a<0.54$ and $|\kappa|<0.29$ give $\|I-A\|_2<0.83$, so $q$ is locally contractive. Numerically $\rb\simeq0.28840120$; taking $\rho_0=\rb/2$ yields $(\rho_-,\rho_+)\simeq(0.144201,0.288401)$. All nonterminating directions have the common distribution in \eqref{eq:frequency}, which does not determine $\rho_-$ because $\log$ is unbounded at zero.

The minimization does not cancel the nonlinearity in \eqref{example}. For $x=t(1,1)^T/\sqrt2$, set $\xi=a+\kappa$, $P_x=p(x)=\xi t^2$, and $\mu=\kappa^2-a^2<0$. A direct expansion of the coefficient of $Ax$ in $x-x_+$ gives
\[
 \alpha(1+P_x)=\frac1{1+\xi^2}+\frac{2(1-\mu)\xi^2}{(1+\xi^2)^2}P_x+O(P_x^2).
\]
The leading term is $b(x)$ and the quadratic correction is nonzero.}

\paragraph{The closest visit}
Under the bound in the next lemma, only the closest visit can change the mean logarithm by order one. For related logarithmic sums along rotations see \citet{borda}. We prove the following estimate in Appendix~\ref{app:construct}.

\begin{figure}[!htbp]\centering
\includegraphics[width=.78\linewidth]{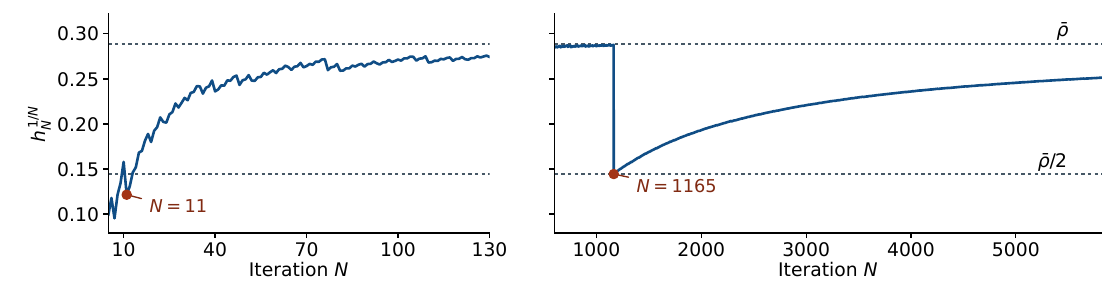}
\caption{Two close visits at $n=10$ and $1164$ on one orbit of \eqref{example} with $\|x_0\|_2=10^{-3}$. Dots mark $N=n+1$ on different time scales. The initial scale affects the first drop. The second takes $h_N^{1/N}$ from $0.287687$ to $0.144376$, near $\rb/2$. See \ref{sm:visits} for details.}\par\smallskip\begingroup\raggedright\small\noindent\textbf{Alt text:} Two time scales of one root-factor history. Close visits cause drops at iterations 11 and 1165; after each drop the factor recovers toward the phase-average line.\par\endgroup\label{fig:visits}
\end{figure}

\begin{lemma}[One exceptional term]\label{trim}
In Theorem~\ref{spectrum} assume $-\log\dist(u_k,Z)=O(k+1)$ on a nonterminating orbit. For $B_N^*=\max_{0\le k<N}(-\log \dist(u_k,Z))$ we have
\begin{equation}\label{trimresult}
 \frac{\log h_N}{N}=\log\rb-\frac{B_N^*}{N}+o(1).
\end{equation}
The same identity holds for $N^{-1}\sum_{k=1}^N\log\theta_k$.
\end{lemma}
A close visit at step $n$ first affects $h_{n+1}$. While $B_N^*=cn+O(1)$, \eqref{trimresult} predicts $h_N^{1/N}\simeq\rb e^{-cn/N}$. For $c=\log 2$ and large $n$, this gives a drop to about $\rb/2$ followed by recovery toward $\rb$ as $N/n$ grows (Figure~\ref{fig:visits}).

\paragraph{Proof of Theorem~\ref{spectrum}}
For $0<\rho_0<\rb$ set $c=\log(\rb/\rho_0)$. We seek visits with $\dist(u_n,Z)\asymp e^{-cn}$. Fix $z_1\in Z$ and put $\xi_k=\Phi_k^{-1}(z_1)$. Every initial phase lies within $C/L$ of some $\xi_k$ with $L\le k<2L$ for large $L$. Choose $\xi_n$ inside the desired arc. Take an interval on each side at distances $e^{-cn}$ to $2e^{-cn}$. Choosing $L$ of order $e^{cn}$ lets us repeat this construction inside each interval. The disjoint branches give uncountably many nonterminating directions after removing the countable terminating set. By Appendix~\ref{app:construct}, their visit times satisfy
\begin{equation}\label{target}
 n_{j+1}\asymp e^{cn_j},\quad \dist(u_{n_j},Z)\asymp e^{-cn_j},\quad
 \dist(u_k,Z)\gtrsim e^{-cn_j}\quad(n_j<k<n_{j+1}).
\end{equation}
The last estimate relies on the extra factor of order $e^{-cn_j}$ by which a close visit shrinks the radius. This reduces all later phase errors.
Thus $-\log \dist(u_k,Z)\le ck+O(1)$ along the constructed orbit. More precisely,
\begin{equation}\label{profile}
 B_N^*=c n_j+O(1)\qquad(n_j<N\le n_{j+1}).
\end{equation}
The visit at $n_j$ gives the lower bound and \eqref{target} controls all losses up to $n_{j+1}-1$. Hence $B_N^*/N$ has upper limit $c$ at $N=n_j+1$ and lower limit zero at $N=n_{j+1}$. Lemma~\ref{trim} gives the desired endpoints. The cases $\rho_0=0,\rb$ follow from Theorem~\ref{thm:cubic}.

It remains to show that every value between these endpoints is an accumulation point. Let $y_N$ denote either root sequence in \eqref{spec}. For $h_0<1$, both lie in $[0,1]$ and $y_{N+1}\le y_N^{N/(N+1)}$, since each reduction factor is at most one. Upward increments are at most $\max_{0\le y\le1}(y^{N/(N+1)}-y)\le1/(N+1)$. Every interior level is therefore crossed upwards infinitely often with vanishing overshoot.

Appendix~\ref{app:construct} proves the assertions about positive lower factors and dimension.

\subsection{Persistence under perturbations}\label{sec:persistence}
We no longer require invariant eigenlines. We choose a starting direction so that the nonlinear orbit tracks a linear one closely enough to control relative errors in \eqref{dyn}.

\begin{theorem}\label{thm:persistence}
Under Assumption~\ref{ass:standing} with $A$ given by \eqref{ex}, fix $\rb^{1+\nu/2}<\rho_0<\rb$ and a nonempty open arc of initial residual directions. For every sufficiently small $h_0>0$, uncountably many directions in this arc give nonterminating orbits satisfying \eqref{spec}. Both $\theta_k$ and $h_k/h_{k-1}$ have the limiting distribution in \eqref{eq:frequency}.
\end{theorem}
\begin{proof}
Apply Theorem~\ref{spectrum} to $g(x)=x$, $q(x)=(I-A)x$. In the notation of Section~\ref{app:cubic}, choose a closed interval $I$ with $0<|I|<1/2$ and $W(I)$ inside the arc. For uncountably many $t\in I$, the phases $t_k=t+k\Omega$ give
\[
 P_0=1,\qquad P_N=\prod_{k=0}^{N-1}f_0(t_k)>0,\qquad \Acc(P_N^{1/N})=[\rho_0,\rb].
\]
Choose $\log(\rb/\rho_0)<c<(\nu/2)\log(1/\rb)$. The identity $f_0(t_k)=P_{k+1}/P_k$ and the endpoint bounds give $\liminf_k k^{-1}\log f_0(t_k)\ge\log(\rho_0/\rb)>-c$. Thus $f_0(t_k)\ge e^{-ck}/m$ for all $k$ with some integer $m\ge1$. One $m$ works for uncountably many $t$.

Since $2c<\nu\log(1/\rb)$, choose $\gamma>\rb$ and $\lambda>c$ with $\gamma^\nu e^{c+\lambda}<1$. Theorems~\ref{uniform} and~\ref{classification} give $h_k\le C h_0\gamma^k$ for small $h_0$. Put $w_k=w_0e^{-\lambda k}$ and $I_k=[t_k-w_k,t_k+w_k]$. Take $0<w_0<1/8$ so small that $W(I_0)$ stays in the arc and $f_0(u)\ge e^{-ck}/(2m)$ throughout $I_k$ by Lipschitz continuity. Track the residual line $[r_k]=[W(u_k)]$ in turns modulo $1/2$. While $u_k\in I_k$, the error in \eqref{dyn} relative to $\|F(r_k)\|=h_k f_0(u_k)$ is $O(h_k^\nu e^{ck})$. For small $h_0$ the next residual is nonzero. By \eqref{rotation}, $[F(r_k)]=[W(u_k+\Omega)]$. Normalizing and using the smooth phase coordinate near $t_{k+1}$ gives
\[
 |u_{k+1}-u_k-\Omega|\le C h_0^\nu(\gamma^\nu e^c)^k<w_k-w_{k+1}
\]
uniformly in $k,t$. The lift is continuous since $|u_{k+1}-t_{k+1}|<2w_0<1/4$.

Start with $r_0=h_0W(u_0)$ for $u_0\in I_0$, iterating the full residual vector. Suppose $u_0\mapsto u_k$ maps a closed subinterval continuously onto $I_k$ with endpoints in order. Its endpoints then map under $u_{k+1}$ past opposite ends of $I_{k+1}$. Take the first crossing of the right endpoint and the last crossing of the left before it. The closed interval between them works at step $k+1$. Nested intervals give an orbit for each target. Since $w_k\to0$ and $|I|<1/2$, distinct targets require distinct starts.

By \eqref{dyn}, both $\theta_{k+1}$ and $h_{k+1}/h_k$ equal $f_0(t_k)+O(w_k+h_k^\nu)$. Their relative errors are bounded by $Ce^{ck}(w_k+h_k^\nu)$, summable and uniformly below $1/2$ for small $w_0$ and then small $h_0$. Thus both logarithmic sums differ from $\log P_N$ by $O(1)$. Dividing by $N$ gives \eqref{spec}. Equidistribution gives \eqref{eq:frequency}.
\end{proof}

\paragraph{An example without finite termination}
For \eqref{ex} write $x=y_1e_1+y_2e_2$ in an eigenbasis, $Ae_i=\lambda_i e_i$. Perturb \eqref{example} by taking
\[
 g(x)=(1+p(x))x+\varepsilon(y_1^2e_1+y_2^2e_2),\qquad q(x)=x-Ag(x),
\]
with arbitrarily small $\varepsilon\ne0$. Reaching zero in one step from $x\ne0$ requires $Ag(x)$ parallel to $x$. Off the eigenlines this implies $\lambda_1(1+p(x)+\varepsilon y_1)=\lambda_2(1+p(x)+\varepsilon y_2)$, impossible near zero. For $x_k=se_i$ put $y=s-\lambda_i(s+\varepsilon s^2)$, so $q(x_k)=ye_i$. Minimization gives $\theta_{k+1}=0$ but $x_{k+1}=\varepsilon s y\,e_i/(1+\varepsilon(s+y))$. Both lines are invariant. As $\lambda_i\ne1$, convergence on them is quadratic without termination. Since $g'(0)=I$ and $q'(0)=I-A$, Theorem~\ref{thm:persistence} with $\nu=1$ gives, for instance, $(\rho_-,\rho_+)=(0.2,\rb)$ in every open arc for sufficiently small $h_0>0$.

\section{Conclusions and open questions}\label{sec:conclusions}

{\color{black} We have studied the local asymptotic behavior of depth-one nonlinear GMRES and its interpretation as an adaptive relaxation method. Under local smoothness and coercivity assumptions, the linearized residual iteration determines the sharp uniform local convergence factor in finite dimensions. Thus, although the nonlinear residual generally differs from the affine residual model minimized at each step, the linearized model gives an exact characterization of the best uniform local rate.

The behavior of individual trajectories can nevertheless be more complicated. For normal linearizations, the successive residual reduction factors converge along every sufficiently small nonterminating orbit. For nonnormal linearizations, we construct examples in which the residuals converge geometrically but their root convergence factor does not exist. The directions exhibiting failure have measure zero in our examples. Rare, exceptionally strong reductions can affect the root factor even though they do not change the limiting distribution of stepwise reduction factors.

Our analysis also shows that finite convergence histories can conceal the asymptotic rate. In particular, a small perturbation of the linearization can substantially improve the sharp uniform rate while producing a long transient that resembles the unperturbed behavior. Thus, numerical observations over a finite horizon must be interpreted with care when drawing conclusions about asymptotic convergence.

Several questions remain open. Which higher-dimensional nonnormal linearizations guarantee a root limit for every sufficiently small nonterminating orbit? Can failure of the root limit occur for a set of initial directions of positive measure? How far can the range of prescribed lower root factors be extended under the perturbations considered here? Extending the analysis to larger NGMRES depths is another natural direction, although it requires tracking a history of residuals. For Anderson acceleration, a related question is whether a computable prediction of the next residual reduction can be accurate enough to support a long-time analysis.}
\section*{Acknowledgements}
The authors used OpenAI's ChatGPT to develop and check mathematical arguments, including the uniform rate bound, the planar classification, the transient estimates and the construction of prescribed root factors, and to assist with literature searches, drafting, editing, figures and numerical verification code. Feedback from Claude and Perplexity also informed the revisions. The authors assume responsibility for all content.

\appendix
\section{Estimates for prescribed visits}\label{app:construct}
We prove the spacing and coverage properties used in \eqref{target}, then show why only one logarithmic term can be exceptional. We use the notation of Section~\ref{app:cubic}.
\subsection{Spacing and coverage}
Here $\Omega=(\sqrt2-1)/2$. Solving $\cos(2t+\psi)=-1/2$ in \eqref{phase} and converting the angle to turns gives
\begin{equation}\label{zeros}
 Z=z+\{0,1/6,1/2,2/3\}\pmod1,\qquad z=1/6-\psi/(4\pi).
\end{equation}
There are constants $\sigma_0,\sigma_1>0$ such that for every $m\ge1$ and $z_1,z_2\in Z$,
\begin{equation}\label{sep}
 \dist(z_1+m\Omega,z_2)\ge \sigma_0/m .
\end{equation}
For $z_1\in Z$ and integer $L\ge1$, the points $z_1-k\Omega$ with $L\le k<2L$ form a $\sigma_1/L$ net, meaning every phase is within $\sigma_1/L$ of this block. To see both claims, note that $\Omega$ satisfies $4\Omega^2+4\Omega-1=0$. At the nearest rational with denominator $m$ the polynomial has absolute value at least $1/m^2$. The mean value theorem gives $\dist(m\Omega,0)\ge d/m$ with $d>0$. Apply this to $6m$ and use \eqref{zeros} to obtain \eqref{sep}. For the net, the pigeonhole principle gives a reduced $p/q$ with $1\le q\le L$ and $|q\Omega-p|\le1/L$. Then $q\ge dL$. The first $q$ multiples of $\Omega$ approximate the uniform $q$-grid within $1/L$. After translation and reflection the covering radius is still at most $1/L+1/(2q)$.

\subsection{Choosing the initial direction}\label{app:choice}
Fix $z_1\in Z$. The initial phase $\xi_k=\Phi_k^{-1}(z_1)$ gives $u_k=z_1$ and termination by step $k+1$. By \eqref{lift}, $\dist(\beta(\xi_k),z_1-k\Omega)\le C\delta\eta^k$. Since $\beta^{-1}$ is uniformly Lipschitz, the $\xi_k$ for $L\le k<2L$ form a $\sigma_2/L$ net for large $L$, uniformly in $\delta$. Both $\Phi_k$ and $\Phi_k^{-1}$ are $2$-Lipschitz.

\begin{figure}[tbp]
\centering\includegraphics[width=.88\linewidth]{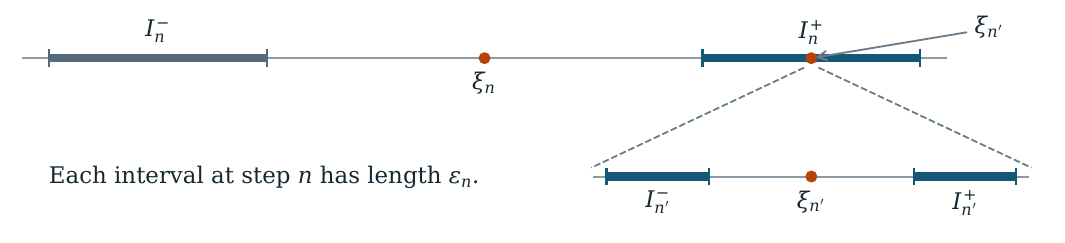}
\caption{One step of the construction in initial phase. The lower line magnifies a neighborhood of $\xi_{n'}$ inside $I_n^+$. Each child stays at least $\ee_{n'}$ from the terminating phase $\xi_{n'}$.}\par\smallskip\begingroup\raggedright\small\noindent\textbf{Alt text:} A schematic of nested intervals around terminating phases. A magnified parent interval contains two smaller disjoint child intervals on opposite sides of a later terminating phase.\par\endgroup\label{fig:nested}
\end{figure}

Fix $c=\log(\rb/\rho_0)>0$, and put $\ee_n=e^{-cn}$. In any requested open arc choose a large $n_1$ with $\xi_{n_1}$ well inside it, using the net property. For each chosen $n$, take the two closed intervals in local lifts
\[
 I_n^+=[\xi_n+\ee_n,\xi_n+2\ee_n],\qquad I_n^-=[\xi_n-2\ee_n,\xi_n-\ee_n].
\]
Choose either initial interval as parent and set $L=\lceil K/\ee_n\rceil$ with $K>8\sigma_2+2$. Since $\sigma_2/L<\ee_n/8$, the net gives $n'\in[L,2L)$ with $\xi_{n'}$ within $\ee_n/8$ of the parent's midpoint. As $\ee_{n'}=o(\ee_n)$, both children fit inside (Figure~\ref{fig:nested}).

Repeat in each child. Since the children are disjoint and their lengths tend to zero, each infinite sequence of signs determines a distinct limiting phase.

Each $\Phi_k$ has only finitely many preimages of $Z$, so we discard at most countably many terminating directions. For every remaining limit $t$ the chosen times satisfy
\begin{equation}\label{sm:target}
 n_{j+1}\asymp e^{c n_j},\qquad \dist(u_{n_j},Z)\asymp \ee_{n_j},
\end{equation}
so $n_{j+1}$ grows exponentially in $n_j$. The derivative bounds and separation of the zeros give $\ee_{n_j}/2\le \dist(u_{n_j},Z)\le4\ee_{n_j}$ for large $n_1$. The initial diffeomorphisms of Section~\ref{app:cubic} allow any open arc of state or residual directions.

\subsection{Excluding deeper visits between prescribed times}
Let $n=n_j$, $n'=n_{j+1}$, $n<k<n'$. By \eqref{restart}, $|s_k|\le |s_{n+1}|\le C\delta\eta^n\ee_n$. Compare $u_{n'}$ with $u_k+(n'-k)\Omega$. Applying \eqref{sep} to the nearest zeros for these two phases gives
\begin{equation}\label{gap}
 \dist(u_k,Z)\ge \frac{\sigma_0}{n'-k}-\dist(u_{n'},Z)-C|s_k|
 \ge \frac{\sigma_0}{2n'}\gtrsim\ee_n .
\end{equation}
The subtracted terms are $o(1/n')$ by \eqref{sm:target}, since $n'\ee_{n'}\to0$ and $n'\eta^n\ee_n=O(\eta^n)$. Without the extra factor $\ee_n$ from step $n+1$, the estimate would restrict $c$.

\subsection{One exceptional logarithm}
Set $X(u)=-\log\dist(u,Z)$. Since the zeros of $m_0$ are simple, $\log f_0+X$ extends continuously across $Z$. By \eqref{lift} the phases are equidistributed for continuous tests, including $\min(X,L)$ for each fixed $L>0$. To prove Lemma~\ref{trim} it remains to verify
\[
 \frac1N\left(\sum_{k<N} X(u_k)-B_N^*\right)\longrightarrow \int_\T X(u)\dd u .
\]
Discard $k<K_N=\lceil C_0\log N\rceil$, with $C_0$ chosen so $\eta^{K_N}\le N^{-2}$. Their total is $O((\log N)^2)$ by hypothesis. Replacing the overall maximum by the maximum on the remaining indices changes it by at most the same order.

For $K_N\le i<j<N$, \eqref{sep} and \eqref{restart} give $\dist(u_i,Z)+\dist(u_j,Z)\ge\sigma_0/N-O(N^{-2})\ge\sigma_0/(2N)$ for large $N$. Taking $z_1=z_2$ gives the same separation for the phases themselves. Delete the smallest distance. The sum bound forces every remaining distance to be at least $\sigma_0/(4N)$. Packing the phases into four arcs about $Z$ bounds the count below $r$ by $C(1+Nr)$. Write $y_+=\max\{y,0\}$. On the retained index set $I$, use $(X-L)_+=\int_L^\infty\mathbf1_{\{X>v\}}\,dv$. Integrating the count gives
\[
 \frac1N\sum_{k\in I} (X(u_k)-L)_+
 \le \frac1N\int_L^{\max\{L,\log(4N/\sigma_0)\}} C(1+Ne^{-v})\dd v
 \le C'\big((\log N)/N+e^{-L}\big).
\]
For a fixed truncation the deletions have vanishing relative weight. Take $N\to\infty$ and then $L\to\infty$. This proves the assertion for $X$ and therefore \eqref{trimresult} by \eqref{logs}.

\subsection{Recovery for positive lower factors}
We show that $\rho_->0$ implies $\rho_+=\rb$. Indeed, $-\log h_{k+1}=O(k+1)$ and $h_{k+1}\le C h_k \dist(u_k,Z)$, so Lemma~\ref{trim} applies. If $B_N^*=o(N)$ we are done. Otherwise $-\log \dist(u_k,Z)\ge\ee k$ for some $\ee>0$ and arbitrarily large $k$. Take $N=k^2$. Then $k\ge K_N$ and $\dist(u_k,Z)<\sigma_0/(4N)$, so the packing argument bounds every other late logarithm by $O(\log k)$. Early terms are also $O(\log k)$ and the selected term is $O(k)$. Thus $B_{k^2}^*=O(k)$, so \eqref{trimresult} gives $h_{k^2}^{1/k^2}\to\rb$ along this subsequence. The upper bound $\rho_+\le\rb$ proves equality.

\subsection{Size of the exceptional set}
Suppose $h_N^{1/N}$ fails to converge to $\rb$. Apart from countably many terminating directions, we must have $\dist(u_k,Z)<e^{-k/m}$ infinitely often for some integer $m\ge1$. Otherwise $-\log \dist(u_k,Z)=o(k)$, so $B_N^*=o(N)$ and Lemma~\ref{trim} applies. By \eqref{lift}, four arcs of length at most $4e^{-k/m}$ cover the preimage under $\Phi_k$. For fixed $m$, the $s$-powers of these lengths are summable over $k$ for every $s>0$. Tail covers and a countable union over $m$ give Hausdorff dimension zero. The bi-Lipschitz changes to state and residual directions preserve this dimension, completing the proof of Theorem~\ref{spectrum}.

\begingroup
\color{black}
\section{Supplementary numerical examples and estimates}\label{app:supplement}
The numerical scripts and data accompany this preprint as ancillary files. See \texttt{anc/INDEX.txt} for instructions.

We use $H'$ for the dual of a real Hilbert space $H$ and its induced norm for all residuals. For a nonzero residual $r=g(x)$ and preliminary iterate $q(x)$ put $d=r-g(q(x))$. Assume $d\ne0$. With $\alpha=(r,d)/\|d\|^2$, the next iterate is $x_+=x+\alpha(q(x)-x)$. At the root $x^*$ let $G=g'(x^*)$ and $Q=q'(x^*)$. Assume $G:H\to H'$ is a bounded isomorphism. Set $A=G(I-Q)G^{-1}$. We compare the minimized factor $\theta=\|r-\alpha d\|/\|r\|$ with the actual ratio $\|g(x_+)\|/\|r\|$ and with the predicted factor
\[
 \phi(r)=\min_{\beta\in\mathbb R}\frac{\|r-\beta Ar\|}{\|r\|}.
\]
All three use the residual inner product. At step $k$ write $r_k=g(x_k)$, $h_k=\|r_k\|$, and $\theta_{k+1}=\theta$. Write the limiting step-wise rate, when it exists, as $\theta_*$.

\subsection{Simple nonlinear examples}\label{sm:simple}

For the tests in Figure~\ref{fig:normal-main} take the Euclidean norm on $\mathbb R^2$ and
\[
g(x)=\begin{pmatrix}x_1+x_1x_2\\x_2+x_1^2\end{pmatrix},\qquad q(x)=x-Bg(x).
\]
At $x^*=0$ we have $G=I$ and $A=B$. We compare a symmetric matrix with a nonsymmetric normal matrix,
\[
 B_1=\begin{pmatrix}0.2&0\\0&0.8\end{pmatrix},
 \qquad
 B_2=\begin{pmatrix}0.5&-0.3\\0.3&0.5\end{pmatrix}.
\]
For $B_1$ the limiting factor is at most $0.6$. For $B_2$, $(B_2r,r)_{H'}=0.5\n{r}^2$ and $\n{B_2r}^2=0.34\n{r}^2$. Hence $\phi(r)=\theta_*=3/\sqrt{34}\simeq0.514496$ for $r\ne0$.

For each $B$ start at $(0.1,0.1)^T$, $(0.1,0.05)^T$, $(0.05,0.1)^T$ and $(0.025,0.1)^T$. Stop at step 30 or when $h_k<10^{-14}$. Figure~\ref{fig:hist} complements the minimized factors in the article with actual residual norms. For $B_1$, the last factors are $0.565820$, $0.599322$, $0.394266$ and $0.219240$, respectively. The bound $0.6$ applies asymptotically, so early factors can exceed it. For $B_2$, all four runs approach the predicted factor and have nearly identical final slopes.
\begin{figure}[htbp]\centering
\includegraphics[width=.48\linewidth]{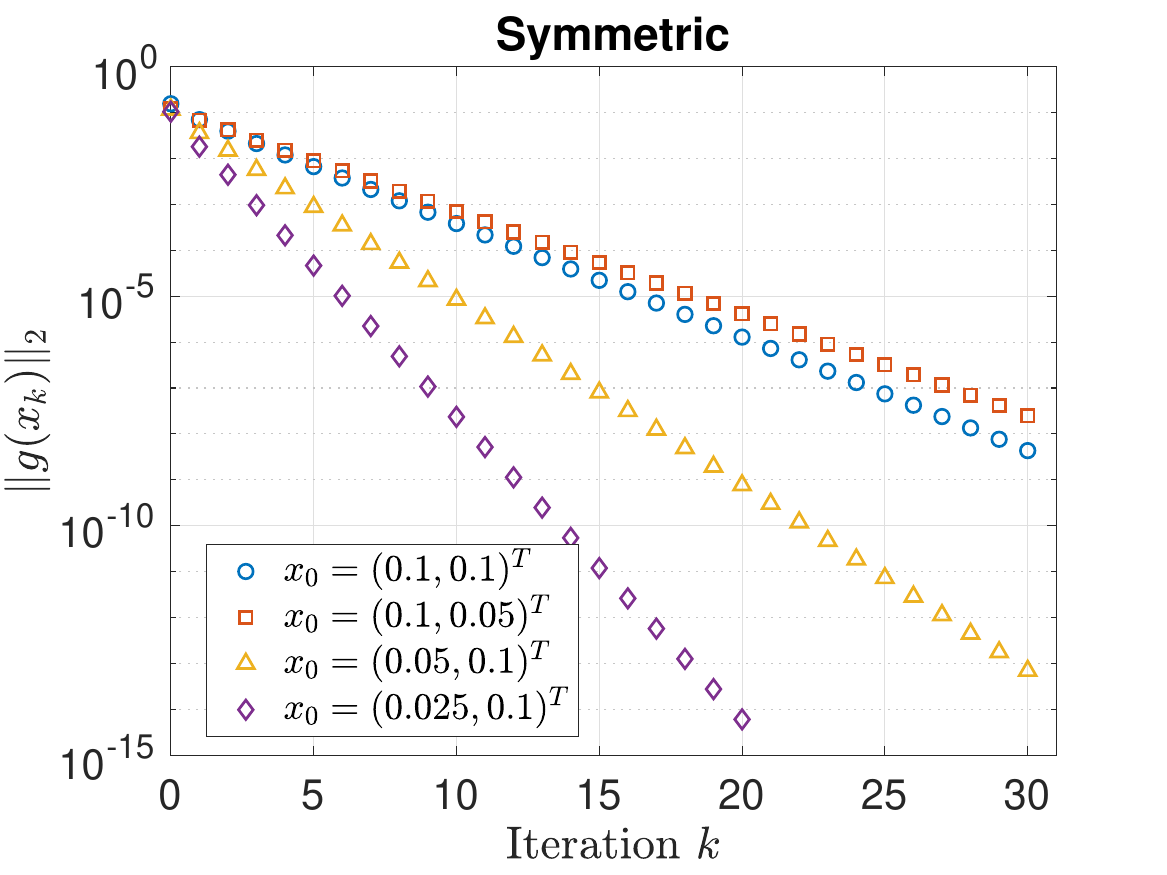}\hfill
\includegraphics[width=.48\linewidth]{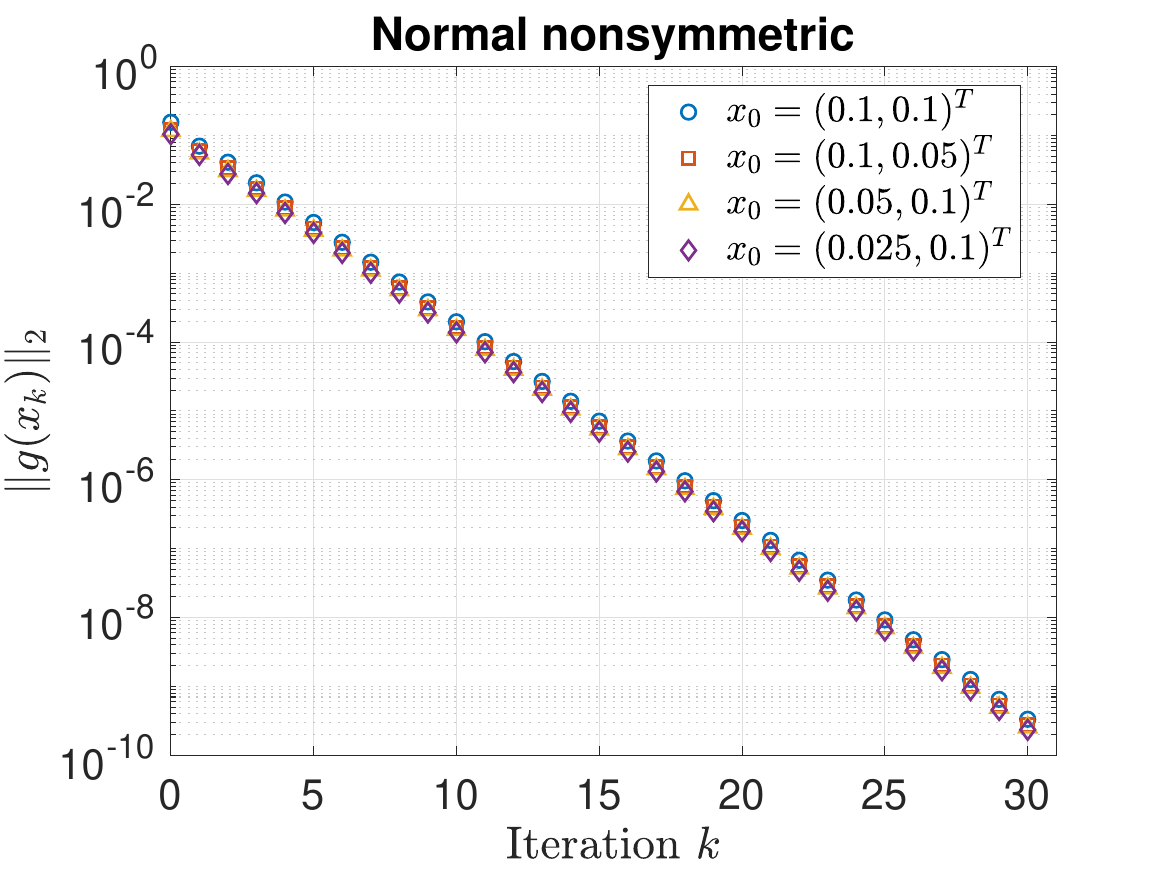}
\caption{Residual norms for $B_1$ (left) and $B_2$ (right) from the starts in Figure~\ref{fig:normal-main}.}\par\smallskip\begingroup\raggedright\small\noindent\textbf{Alt text:} Residual norms versus iteration for four starts for each of two matrices. The symmetric case shows different slopes, whereas the nonsymmetric normal case shows nearly matching slopes.\par\endgroup\label{fig:hist}
\end{figure}

The script \texttt{small\_examples.py} checks these factors, the period-three means in \ref{sm:period} and the coefficients for the cubic example in Section~\ref{sec:cubic}.

\subsection{A nonlinear elliptic problem}\label{elliptic-example}

For a bounded Lipschitz domain $\Omega\subset\R^2$ and a source $f\in L^2(\Omega)$, we consider the Dirichlet problem
\begin{align*}
 -\Delta u+u^3&=f &&\text{in }\Omega,\\
u&=0 &&\text{on }\partial\Omega.
\end{align*}

Equip $H=H_0^1(\Omega)$ with the gradient inner product. Writing $\langle\cdot,\cdot\rangle$ for duality, we define the weak residual $g:H\to H'$ by
\[
 \langle g(u),v\rangle=(\nabla u,\nabla v)_{L^2}+(u^3,v)_{L^2}-(f,v)_{L^2}.
\]

The Sobolev embedding into $L^6(\Omega)$ implies that $g$ is smooth as a map from $H$ into $H'$. Its derivative at the solution $u^*$ is given by
\[
 \langle Gw,v\rangle=(\nabla w,\nabla v)_{L^2}+(3(u^*)^2w,v)_{L^2}.
\]
The operator $G$ is symmetric and bounded, with $\langle Gw,w\rangle\ge\|w\|^2$.

Thus $G$ is a bounded isomorphism by the Lax--Milgram theorem. For a relaxation parameter $\omega>0$, define $q$ via $z\in H$ by
\[
 (\nabla z,\nabla v)_{L^2}=(f-u^3,v)_{L^2}\quad(v\in H),\qquad
 q(u)=(1-\omega)u+\omega z .
\]

With the Riesz map $\mathcal R:H\to H'$ for the gradient inner product, $q(u)=u-\omega\mathcal R^{-1}g(u)$. Thus $A=\omega G\mathcal R^{-1}$ is self-adjoint and coercive in $H'$. Theorem~\ref{conv} guarantees convergence of the ratios for all sufficiently close nonterminating starts. Taking $0<\omega<2/\|G\mathcal R^{-1}\|$ also makes $q$ locally contractive.

We take $\Omega=(0,1)^2$,  and consider a localized source of the form
\[
 f(x,y)=1000\exp\left(-\frac{(x-0.3)^2+(y-0.5)^2}{2(0.1)^2}\right).
\]
This localized source produces a substantial cubic reaction. Diffusion transports the substance away from the source, and the homogeneous boundary absorbs it.

We use continuous piecewise linear elements on a uniform triangular mesh of spacing $h=1/64$. With stiffness matrix $K_h$ the dual norm of the assembled residual $r$ is $\|r\|_{H_h'}=\sqrt{r^T K_h^{-1}r}$. Figure~\ref{fig:elliptic-fields} shows the source and the discrete solution $u_h^*$.

\begin{figure}[htbp]
\centering
\includegraphics[width=.38\textwidth]{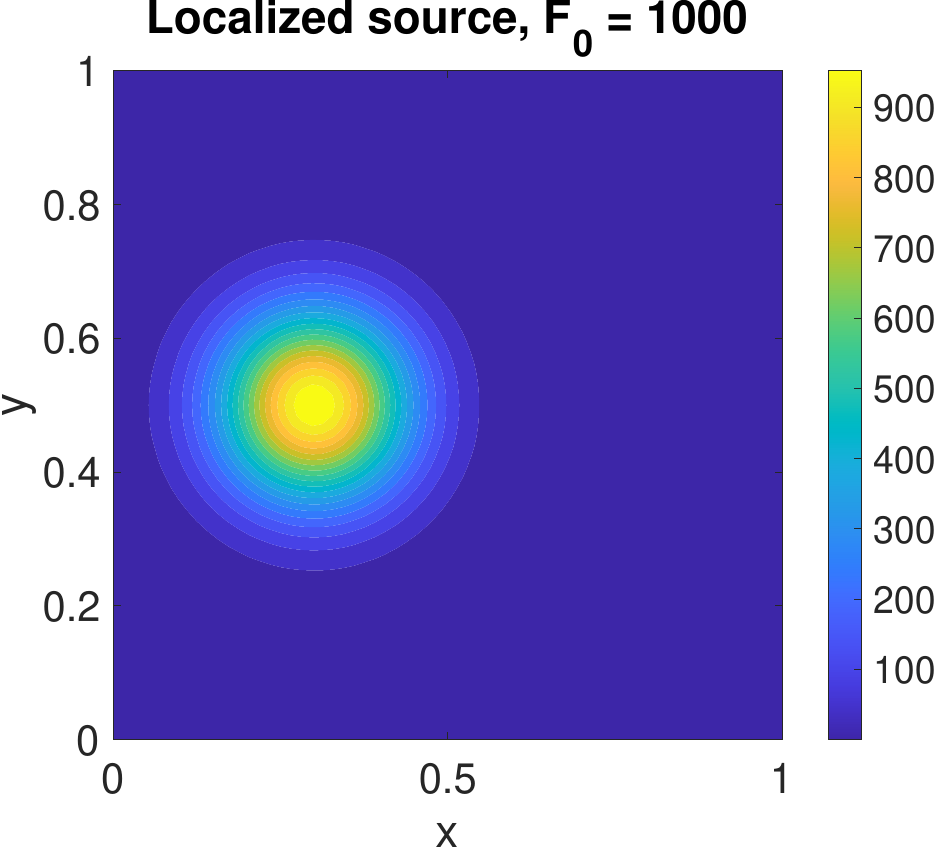}\hfill
\includegraphics[width=.38\textwidth]{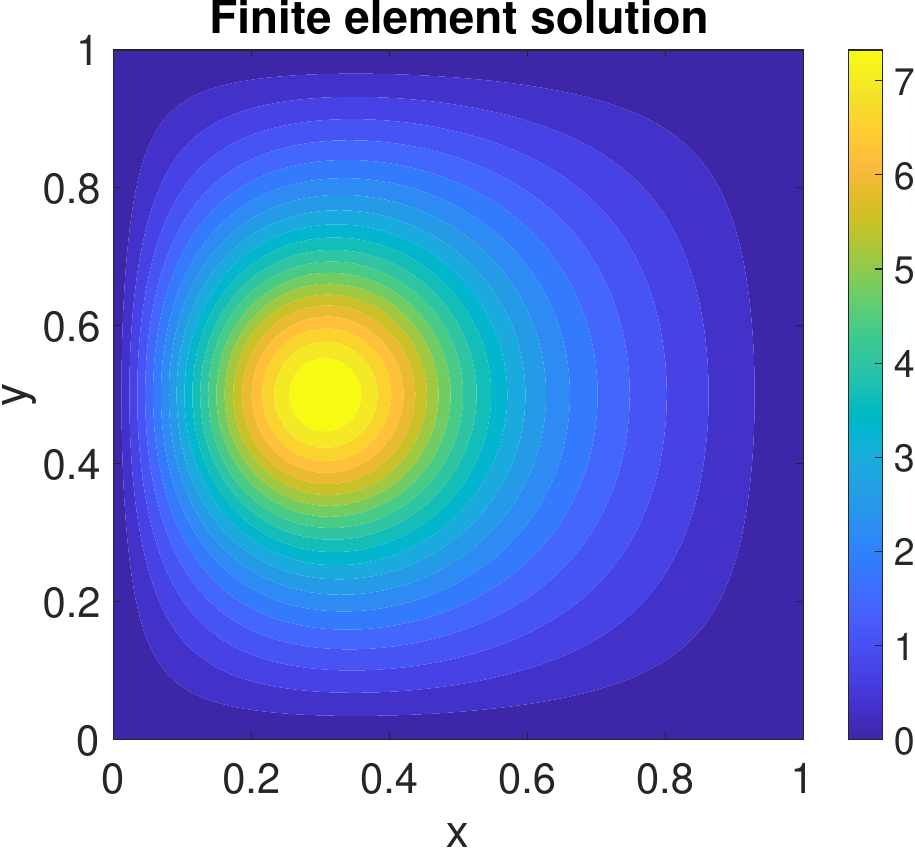}
\caption{Gaussian source (left) and finite element solution (right).}\par\smallskip\begingroup\raggedright\small\noindent\textbf{Alt text:} Two heat maps on a unit square. The localized Gaussian source is centered near (0.3, 0.5); the finite element solution has a broader peak near the source and vanishes at the boundary.\par\endgroup
\label{fig:elliptic-fields}
\end{figure}

Let $J_h(u_h^*)$ be the discrete Jacobian at $u_h^*$. The reaction term is positive semidefinite, so the eigenvalues of $J_h(u_h^*)z=\lambda K_hz$ lie in $[1,\lambda_{\max}]$, where $\lambda_{\max}$ denotes the largest one. We estimate it numerically and set $\omega=2/(1+\lambda_{\max})$. The self-adjoint bound in Section~\ref{sec:decay} gives
\[
 \theta_*\le\frac{\lambda_{\max}-1}{\lambda_{\max}+1}.
\]
Figure~\ref{fig:elliptic-main} shows the estimated bound and the minimized factors. Figure~\ref{fig:elliptic-rates} gives the corresponding residual histories.

\begin{figure}[htbp]
\centering

\includegraphics[width=.34\textwidth]{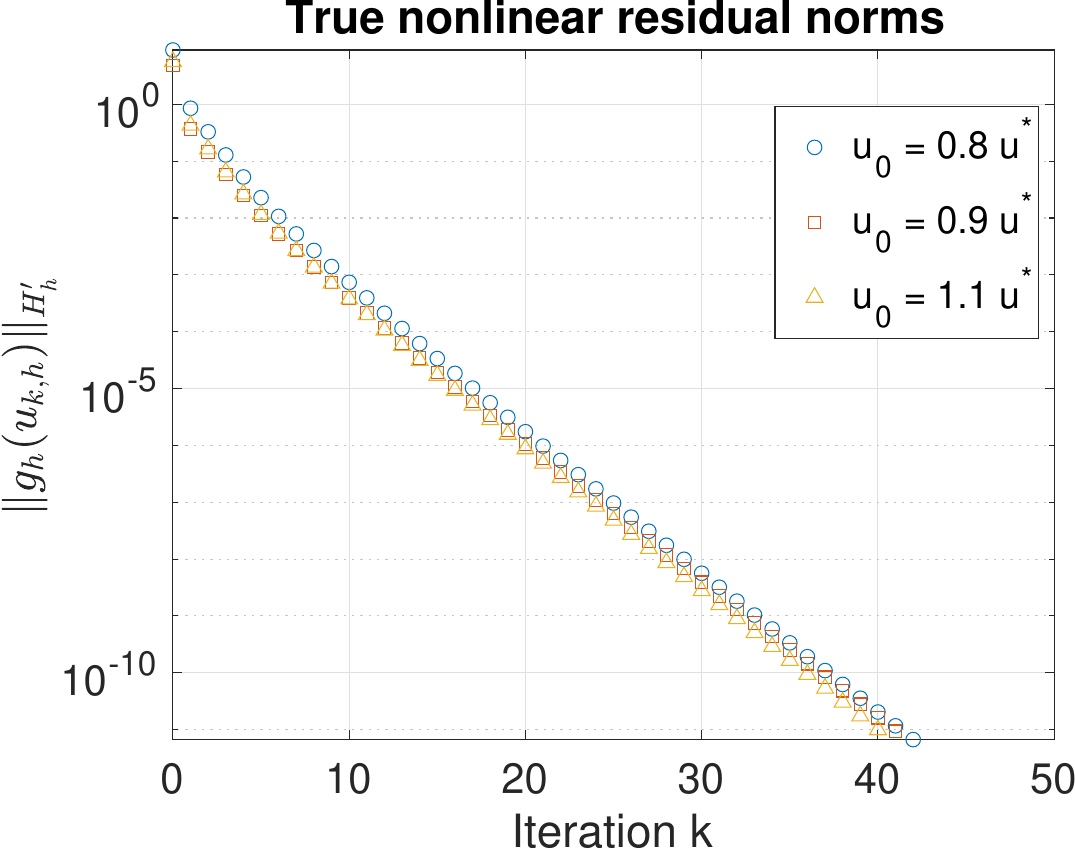}
\caption{True residual norms for the three initial guesses in Figure~\ref{fig:elliptic-main}.}\par\smallskip\begingroup\raggedright\small\noindent\textbf{Alt text:} True residual norms versus iteration on a logarithmic vertical axis for three starting guesses. All three decrease toward the stopping tolerance over roughly forty iterations.\par\endgroup
\label{fig:elliptic-rates}
\end{figure}

The three runs from $0.8u_h^*$, $0.9u_h^*$ and $1.1u_h^*$ last 42, 41 and 40 steps, respectively. Finite histories do not identify exact limits, and roundoff can affect later factors. The script \texttt{iteration\_histories.py} recomputes the fields and histories in \ref{sm:simple}--\ref{sm:period}.

\subsubsection{Equal weights in two modes}
The three starts perturb $u_h^*$ along one line. Moreover, optimally relaxed linearized Richardson iteration has the same spectral bound. To test a direction-dependent prediction we excite two Jacobian modes. In \texttt{modal\_check.py} each mesh square has a southwest--northeast diagonal. We map a five-by-five Gauss rule to each triangle and solve from zero by Newton's method until the assembled residual has Euclidean norm below $5\cdot10^{-13}$.

Let $\delta>0$ set the perturbation size. Take the largest two generalized eigenvalues in increasing order, $\lambda_1\simeq1.73480$ and $\lambda_2\simeq3.89823$, with $K_h$-orthonormal eigenvectors $z_i$ oriented so that the entry of largest magnitude is positive. The start
\[
 u_h^*+\frac{\delta}{\sqrt2}(z_1/\lambda_1+z_2/\lambda_2)
\]
gives equal linearized residual weights. For equal weights the linear prediction is
\[
 |\lambda_2-\lambda_1|/\sqrt{2(\lambda_1^2+\lambda_2^2)}\simeq 0.358529 .
\]
Table~\ref{tab:mode} tests the additive estimates in \eqref{dyn} with $\nu=1$. Using the actual initial residual and its dual norm, set
\[
 E_1=\frac{|\theta_1-\phi(r_0)|}{h_0},\qquad
 E_2=\frac{|h_1/h_0-\theta_1|}{h_0}.
\]
As $h_0$ decreases by two orders of magnitude both scaled errors remain nearly constant. This is consistent with first-order errors in $h_0$. As $\delta$ decreases, the factors at steps 5 and 10 approach the prediction. Other modes and roundoff can affect later reductions.

\begin{table}[htbp]
\centering
\caption{Equal weights with $\omega=2/(1+\lambda_2)$. The scaled errors use unrounded values.}\label{tab:mode}
\setlength{\tabcolsep}{3pt}\begin{tabular}{@{}rccccccc@{}}\toprule
$\delta$&$\phi(r_0)$&$\theta_1$&$h_1/h_0$&$E_1$&$E_2$&$\theta_5$&$\theta_{10}$\\\midrule
$10^{-2}$&0.358515&0.358488&0.358490&$2.6812\cdot10^{-3}$&$1.4820\cdot10^{-4}$&0.358564&0.358566\\
$10^{-3}$&0.358528&0.358525&0.358525&$2.6807\cdot10^{-3}$&$1.4794\cdot10^{-4}$&0.358533&0.358533\\
$10^{-4}$&0.358529&0.358529&0.358529&$2.6810\cdot10^{-3}$&$1.4735\cdot10^{-4}$&0.358530&0.358530\\\bottomrule
\end{tabular}
\end{table}
\subsection{A period-three history}\label{sm:period}
Vary the coefficient $\varepsilon$ in $g(x)=x+\varepsilon(x_1x_2,x_1^2)^T$ with $q(x)=x-Bg(x)$ and
$B=\left(\begin{smallmatrix}.2&.4\\0&.8\end{smallmatrix}\right)$. The linearized direction $(1,1)^T$ has a period-three orbit with geometric mean $0.417882$.

We take $\varepsilon=1$ and start at $x_0=\delta(1,1)^T$
with $\delta=10^{-2},10^{-4}$. Figure~\ref{fig:period-main} shows 33 and 30 steps, respectively, and the moving means $(\theta_{k-2}\theta_{k-1}\theta_k)^{1/3}$. See Figure~\ref{fig:hist3} for the norms and Table~\ref{tab:period} for both runs at step 60.
\begin{table}[htbp]\centering
\caption{Minimized factors at steps 58--60 and their geometric mean, computed at 80 digits.}\label{tab:period}
\begin{tabular}{@{}lrrrr@{}}\toprule
Start & $\theta_{58}$ & $\theta_{59}$ & $\theta_{60}$ & Geometric mean\\\midrule
Linear model &0.141421&0.887755&0.581238&0.417882\\
$\delta=10^{-2}$ &0.112767&0.889610&0.554126&0.381648\\
$\delta=10^{-4}$ &0.141143&0.887774&0.580974&0.417547\\\bottomrule
\end{tabular}
\end{table}
\begin{figure}[htbp]\centering
\includegraphics[width=.52\linewidth]{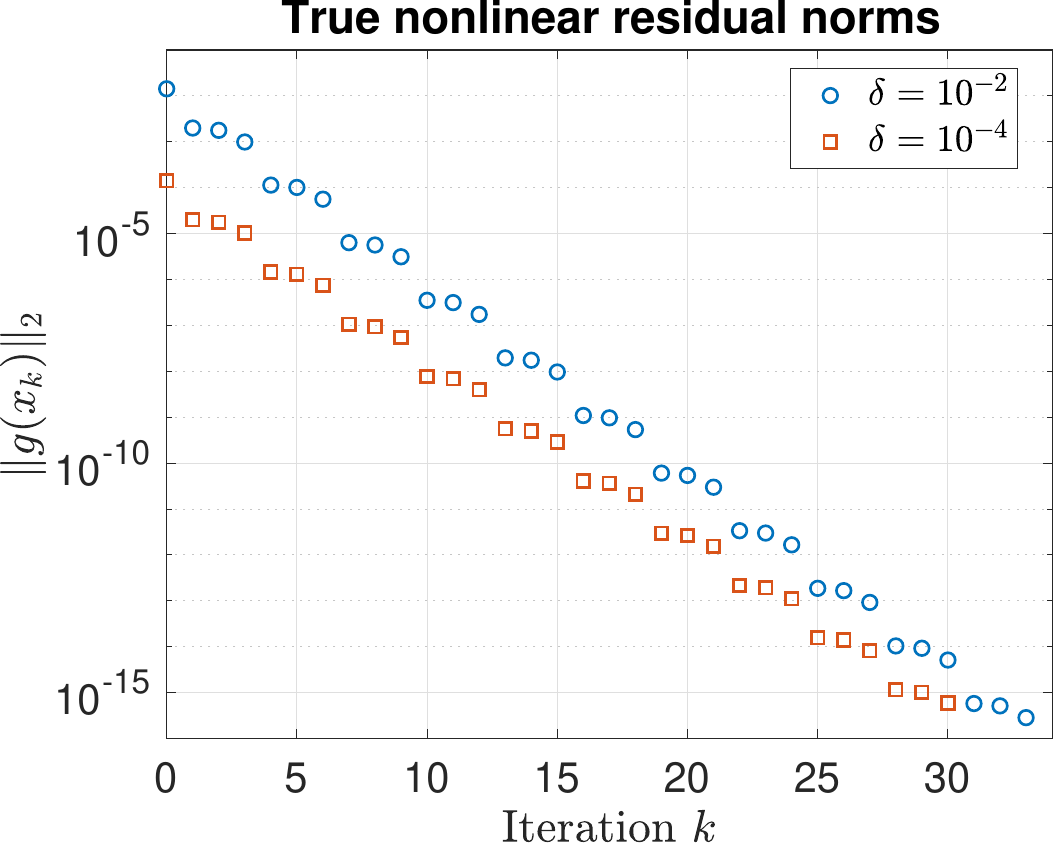}
\caption{Residual histories for the two initial magnitudes in the period-three example.}\par\smallskip\begingroup\raggedright\small\noindent\textbf{Alt text:} True residual norms versus iteration for two starting magnitudes in the period-three example. Both histories decay, with different slopes.\par\endgroup\label{fig:hist3}
\end{figure}

\subsubsection{Coefficients of the three-step expansion}
Here we take $\varepsilon=1$ as in Section~\ref{sec:three}. Let $X=(1,y)^T$, $Y=0$ initially and propagate $x=sX+s^2Y+O(s^3)$, keeping the original $s$ fixed through three updates. Write $N(X)=(X_1X_2,X_1^2)^T$. In $g(x)$ the first two coefficients are $X$ and $R_2=Y+N(X)$. In $d=g(x)-g(q(x))$ they are
\[
 D_1=BX,\qquad D_2=R_2-Y+BR_2-N(X-BX).
\]
None of the three $D_1$ vanishes near $y=1$. Expanding $\alpha=\alpha_0+s\alpha_1+O(s^2)$ gives
\[
 \alpha_0=\frac{X^TD_1}{D_1^TD_1},\qquad
 \alpha_1=\frac{X^TD_2+R_2^TD_1-2\alpha_0D_1^TD_2}{D_1^TD_1}.
\]
Apply the simultaneous update
\[
 (X,Y)\gets(X-\alpha_0D_1,Y-\alpha_0BR_2-\alpha_1 D_1).
\]
After three steps $X=a_3(y)(1,y)^T$, where direct simplification gives
\[
 a_3(y)=\frac{y(3-2y)(2y+1)(3y+2)(8y+1)}
 {(y^2+1)(16y^2+16y+5)(20y^2+4y+1)}.
\]
Thus $a_3(1)=27/370$ and $a_3'(1)=-72471/342250$. Expanding the slope gives $b_3(y)=(Y_2-yY_1)/a_3(y)$. At $y=1$,
\[
 Y=\frac{1}{34225000}\binom{-19656518}{-487529},\qquad b_3(1)=\frac{Y_2-Y_1}{a_3(1)}=\frac{6389663}{832500}.
\]
Extending the root factor continuously to $\delta=0$, we find its right derivative there is
\[
 \frac{a_3'(1)b_3(1)}{3a_3(1)^{2/3}(1-a_3(1))}
 =-\frac{450014837}{56193750}\left(\frac{27}{370}\right)^{1/3}.
\]
The script \texttt{period\_scale.py} checks the rational coefficients and compares this derivative with high-precision three-step averages.

\subsection{Finite histories near a discontinuity}\label{sm:finite}
Let $S=\frac14\diag(1,4)$, $J=\left(\begin{smallmatrix}0&-1\\1&0\end{smallmatrix}\right)$ and $A_j=S+(4j)^{-1}J$. Starting with $v_0=(2,1)^T/\sqrt{5}$, we apply
\[
 y=F_{A_j}(v)=v-\frac{v^TA_jv}{\|A_jv\|_2^2}A_jv,\qquad v_+=y/\|y\|_2.
\]
We use 70 decimal digits and average $\log\|y\|_2$ over the first $n$ steps before exponentiating. Let $R(A)$ be the supremum over unit initial directions of the upper root factor. The entries in Table~\ref{tab:finite} are single-direction lower bounds for the maximum $R_n(A_j)=\max_{\|v\|_2=1}\|F_{A_j}^n(v)\|_2^{1/n}$. For the unperturbed matrix the same initial direction gives $3/5$ at every step. In the last row even a thousand steps barely distinguish the perturbed reduction from $3/5$.

\begin{table}[htbp]
\centering
\caption{One fixed direction at four horizons. The final column gives the worst asymptotic factor proved in the article, with the supremum taken over all directions.}\label{tab:finite}
\begin{tabular}{rccccc}\toprule
$j$ & $n=1$ & $n=10$ & $n=100$ & $n=1000$ & $R(A_j)$\\\midrule
10 &0.630593&0.520533&0.340458&0.330437&$1/3$\\
100 &0.603186&0.599341&0.524797&0.344298&$1/3$\\
1000 &0.600320&0.599993&0.599359&0.524840&$1/3$\\
10000 &0.600032&0.600000&0.599994&0.599359&$1/3$\\\bottomrule
\end{tabular}
\end{table}

Figure~\ref{fig:finite-main} extends the histories to $10^4$ steps. Each tenfold increase in $j$ postpones the first pronounced decrease by roughly a factor of ten. For $j=10^4$ the fixed-direction mean still exceeds $0.52$ at $n=10^4$. At $j=10$ the value $0.330437$ at step 1000 lies below $1/3$. This is possible because $R_n$ maximizes over directions. The estimate in \eqref{plateau} concerns that maximum for small $n/j$.

\subsubsection{Checking the formula at rational angles}
Take $2\le p\le12$, all $1\le m<p$ coprime to $p$, and $a\in\{0.15,0.6,0.94\}$. For each triple use $\psi=m\pi/p$, $S=\diag(1-a,1+a)$, $\kappa=-\sqrt{1-a^2}\cot\psi$ and $A=S+\kappa J$. Let $T_p$ be the Chebyshev polynomial defined by $T_p(\cos t)=\cos(pt)$. We normalize $S^{-1/2}(\cos t,\sin t)^T$ to obtain the starting vector $v$. We compare the direct value $\|F_A^p(v)\|_2$ with
\[
 \frac{|T_p(\cos(\psi)/a)-(-1)^m\sigma|}{T_p(1/a)-\sigma},
 \qquad \sigma=(-1)^p\cos(2pt).
\]
The phases $0,\pi/(2p)$ test both endpoints, while $0.071,0.2197$ radians test the interior. At 70 decimal digits all 540 discrepancies are below $10^{-65}$. The script \texttt{planar\_checks.py} reports the maximum absolute error and reproduces Table~\ref{tab:finite}. The script \texttt{finite\_histories.py} writes all plotted values to \texttt{finite\_histories.csv}.

\subsection{Visits near terminating lines}\label{sm:visits}
Let $\rb$ denote the phase average \eqref{phaseavg}. For Figure~\ref{fig:visits} we use $A,g,q$ from \eqref{ex}--\eqref{example} with $c=\log 2$. Measuring phase in turns, set $\Omega=(\sqrt2-1)/2$ and $z=1/6-\Omega/2$. Take $x_0=10^{-3}W(t)$ with $W$ from Section~\ref{app:cubic}. Starting near $z-n\Omega$, we use the secant method to find the phase $\xi_n$ for which $S^{1/2}x_n$ has angle $2\pi z$ modulo $\pi$. This puts $x_n$ on the line of $W(z)$. To arrange visits at $10$ and $1164$, take $t=\xi_{1164}+\tfrac32\,2^{-1164}$. Then $(t-\xi_{10})2^{10}\simeq-1.255$ in local lifts, so $t\in I_{10}^-\cap I_{1164}^+$ (Appendix~\ref{app:choice}).

A visit at step $n$ affects $h_{n+1}$. At $N=11$ the initial scale still matters. We find $h_N^{1/N}=0.121411$ and $(h_N/h_0)^{1/N}=0.227503$ to six decimals. The second visit gives $h_{1165}^{1/1165}\simeq0.144376$, close to $\rb/2\simeq0.144201$. In \texttt{two\_visits.py}, runs at 430 and 550 digits agree to within $10^{-75}$ in $\log h_N$ and both root sequences through $N=5820$.

\paragraph{The example in Section~\ref{sec:cubic}}
For Figure~\ref{fig:near-hit} take $A=\left(\begin{smallmatrix}1/5&3/10\\0&4/5\end{smallmatrix}\right)$,
$g(x)=(1+\det[\,x\ \ Ax\,])x$, $q(x)=(I-A)x$ and $\|x_0\|_2=10^{-3}$. Here we use radians and set
\[
 P_0=\begin{pmatrix}1&-3/\sqrt{55}\\0&4/\sqrt{55}\end{pmatrix},
 \quad P_0^{-1}JAP_0=0.4 U_\psi,\qquad \psi=\arccos(3/8),
\]
where $U_\psi$ is counterclockwise rotation by $\psi$. With $S=(A+A^T)/2$, we have $P_0^TSP_0=I/5$. Hence after normalization the phases here and in Figure~\ref{fig:phase} differ only by the choice of origin. Normalize $P_0(\cos t,\sin t)^T$ and multiply by $10^{-3}$. The eigenline spanned by $(1,0)^T$ then has phase zero. We solve $(x_{40})_2/(x_{40})_1=0$ near $-40\psi$ modulo $\pi$, using starting phases displaced by $\pm10^{-4}$ from this guess. We add $e^{-70}$ to the computed root. The reference phase is $0.31$ radians.

At $x=x_{k-1}$ we compute $\theta_k=|\det[\,r\;\;d\,]|/(\|r\|_2\|d\|_2)$. On the perturbed orbit $\log_{10}\theta_{41}=-30.1916$. The cumulative geometric mean falls from $0.40011$ to $0.07508$. At step 400 it reaches $0.32561$, versus $0.38662$ for the reference orbit. Runs at 110 and 220 digits agree within $10^{-65}$ in every recorded log factor and cumulative mean. The script \texttt{near\_hit.py} produces the plot and \texttt{near\_hit.csv}.
\begin{figure}[!htbp]\centering
\includegraphics[width=.84\linewidth]{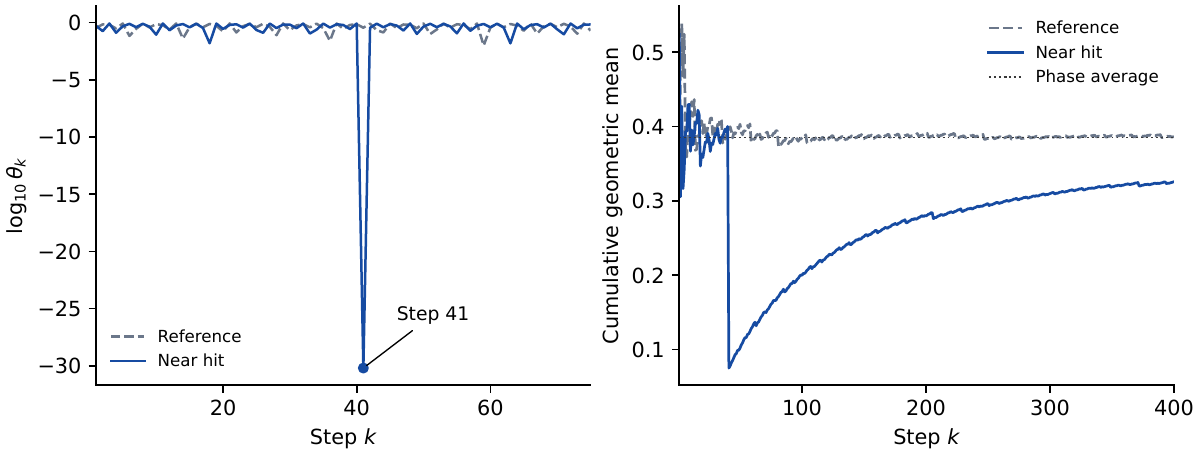}
\caption{Minimized factors (left) and their cumulative geometric means (right). The reference orbit starts at $0.31$ radians. The other starts $e^{-70}$ radians from a phase placing $x_{40}$ on the first coordinate line. The dotted line gives $\rb\simeq0.385170$.}\par\smallskip\begingroup\raggedright\small\noindent\textbf{Alt text:} Two panels compare a reference orbit and one passing close to an eigenline. At step 41 the latter has an exceptionally small one-step factor, followed by a prolonged depression of its cumulative geometric mean.\par\endgroup\label{fig:near-hit}
\end{figure}
\subsection{Quantitative estimates for rational angles and transients}\label{sm:bounds}

We quantify two effects from Sections~\ref{sec:rational}--\ref{sec:transient}. A long rational cycle limits how far $R$ can exceed the phase average. A finite history near a symmetric matrix can nevertheless stay close to the unperturbed rate for many steps.

\subsubsection{Size of a jump} Write $S=\diag(s_1,s_2)$ in an oriented eigenbasis, $0<s_1<s_2$, $A=S+\kappa J$, $a=(s_2-s_1)/(s_2+s_1)$, $\cot\psi=-\kappa/\sqrt{\det S}$ with $0<\psi<\pi$, and $b_0=\cos\psi$. Use $R,R_n$ from \ref{sm:finite} and the phase average $\rb$ from \eqref{phaseavg}.

Write $r_*=a/(1+\sqrt{1-a^2})\in(0,1)$ for $a>0$. For $\psi/\pi=m/p$ in lowest terms, put $u=1$ when $|b_0|\le a$ and $u=(|b_0|+\sqrt{b_0^2-a^2})/a$ otherwise. Then $\rb=r_*u$ by \eqref{mean}. To bound the numerator and denominator in \eqref{cheb}, use $T_p((w+w^{-1})/2)=(w^p+w^{-p})/2$. Since $1/a=(r_*+r_*^{-1})/2$, we have
\[
 T_p(1/a)-1=\frac{(1-r_*^p)^2}{2r_*^p}.
\]
If $|b_0|>a$, the same identity with $w=u$ gives $|T_p(b_0/a)|=(u^p+u^{-p})/2\le u^p$. For $|b_0|\le a$ the bound follows from $|T_p|\le1$ on $[-1,1]$. Thus the numerator is at most $2u^p$. Combining these bounds with the strict inequality of Theorem~\ref{classification} gives
\begin{equation}\label{spike}
 1<\frac{R}{\rb}\le \left(\frac{4}{(1-r_*^p)^2}\right)^{1/p}.
\end{equation}
For fixed $0<a<1$ the relative excess is $O_a(1/p)$, uniformly for $a$ in compact subintervals of $(0,1)$. Long cycles therefore give small jumps.

\subsubsection{A long transient near symmetry}

Write $f_\psi$ for \eqref{phase} at angle $\psi$. For any fixed nonscalar symmetric positive definite $S$, write $\Delta=\psi-\pi/2=\arctan(\kappa/\sqrt{\det S})$. Constants may depend on $S$. As $\kappa\to0$,
\begin{equation}\label{plateau}
 R_n(S+\kappa J)=a+O_S(|\Delta|+(n\Delta)^2)
 \quad\text{whenever } n|\Delta|\text{ is small}.
\end{equation}
The quadratic term comes from the two maxima of $f_{\pi/2}$. Indeed, \eqref{phase} gives
\[
 a^2-f_{\pi/2}(t)^2
 =\frac{a^2(1-a^2)\cos^2(2t)}{1-a^2\cos^2(2t)}.
\]
Thus $f_{\pi/2}$ reaches $a$ at $\pi/4$ and $3\pi/4$ modulo $\pi$, with a quadratic loss near either maximum. The denominator in \eqref{phase} is at least $1-a>0$, so $f_\psi$ differs from $f_{\pi/2}$ by $O_S(|\Delta|)$ uniformly. This gives the upper bound. For the lower bound start at $\pi/4$. At step $k<n$ the phase differs from one of these maxima by $k\Delta$. Each factor, and hence the geometric mean, is at least $a-O_S(|\Delta|+(n\Delta)^2)$. For \ref{sm:finite} this gives $R_n(A_j)=3/5+O(1/j+(n/j)^2)$ for small $n/j$.

Suppose $A_i\to A$ with $\psi_i\ne\psi$ and $\rb(A)<\gamma<R(A)$. Then $R(A_i)\to\rb(A)$ by Section~\ref{sec:rational}. For residual updates $T_i$ under Assumption~\ref{ass:standing}, a local bound at rate $\gamma$ exists for large $i$, but its constant $C_i$ must diverge. For fixed $n$, apply the bound to $\varepsilon v$ with $\|v\|=1$, divide by $\varepsilon$ and let $\varepsilon\downarrow0$ as in \eqref{iterate}. Maximizing gives $C_i\ge (R_n(A_i)/\gamma)^n$. Continuity and $R_n(A)\ge R(A)$ imply $\liminf_i C_i\ge(R(A)/\gamma)^n$ for all $n$, even as the balls shrink.
\subsubsection{Checking the transient time scale}
Take $A_j$ from \ref{sm:finite}. Set $\Delta_j=\arctan(1/(2j))$, $\psi_j=\pi/2+\Delta_j$ and $N_j=\lceil\pi/(2\Delta_j)\rceil$. For $n=j$, \eqref{drift} averages $\log f_{\pi/2}$ over an interval of length $1/2$. Symmetry and monotonicity on either side of the maximum place the optimal center at $\pi/4$. The limiting factor is $0.583363627\ldots$, whereas for $n=N_j$ it is $1/3$.

By \eqref{cost}, $\log C_j(1/2)/j\to0.173930042\ldots$. Our grid estimate is
\[
 E_j=\frac1j\max_{0\le n<N_j}\max_{t\in\mathcal G}
  \sum_{k=0}^{n-1}\log(2 f_{\psi_j}(t+k\psi_j)),\quad
 \mathcal G=\{i\pi/8192:0\le i<8192,\ i\in\mathbb Z\}.
\]
The empty sum is zero and $\log 0=-\infty$. Write $\widehat n_j$ for a maximizing horizon on the grid and $n_j^*$ for one with unrestricted phase. The continuous optimization in Appendix~\ref{app:transient-horizon} gives $n_j^*/j\to 2\arcsin\sqrt{11/27}\simeq1.384536$. In Table~\ref{tab:drift} grid maxima give lower bounds for the exact maxima. No corresponding bound holds for their locations. The script \texttt{transient.py} evaluates the integrals and checks the grid by direct projections.
\begin{table}[!htbp]\centering
\caption{Grid estimates for the two worst factors, the scaled log constant and the maximizing horizon.}\label{tab:drift}
\begin{tabular}{rrrrrr}\toprule
$j$ & $N_j$ & $R_j(A_j)$ & $R_{N_j}(A_j)$ & $E_j$ & $\widehat n_j/j$\\ \midrule
10 & 32 & 0.581620 & 0.349067 & 0.176367 & 1.300\\
100 & 315 & 0.583346 & 0.335021 & 0.173961 & 1.390\\
1000 & 3142 & 0.583363 & 0.333475 & 0.173930 & 1.385\\
5000 & 15708 & 0.583364 & 0.333357 & 0.173930 & 1.385\\ \bottomrule
\end{tabular}
\end{table}

\subsection{Evaluation of the phase average}\label{app:phase-average}
For the phase factor in \eqref{phase}, we obtain \eqref{mean} as follows.
For $a>0$ put $z=e^{iu}$, so $b_0+a\cos u=(az^2+2b_0z+a)/(2z)$. The circle mean of $\log|z-z_0|$ is $\log\max(1,|z_0|)$ by Jensen's formula, also for a root on the circle by an integrable limit. The roots have modulus one for $|b_0|\le a$ and are reciprocal otherwise. Thus
\[
 \frac1{2\pi}\int_0^{2\pi}\log|b_0+a\cos u|\,du
 =\log\frac{a}{2}+
 \begin{cases}
 \log((|b_0|+\sqrt{b_0^2-a^2})/a),&|b_0|>a,\\
 0,&|b_0|\le a .
 \end{cases}
\]
With $b_0=1$ this gives $\log((1+\sqrt{1-a^2})/2)$ for the mean logarithm of each factor under the square root in \eqref{phase}. The square root counts this mean once. Including $a=0$ by direct evaluation gives \eqref{mean}.

For $A=\left(\begin{smallmatrix}0.4&-0.3\\0.3&0.8\end{smallmatrix}\right)$ there is no real eigenline and $2\cos(2\psi)=-46/41$. For rational $\psi/\pi$, $e^{2i\psi}$ and its inverse would be roots of unity. Their rational sum would be an algebraic integer, impossible for $-46/41$. Thus Theorem~\ref{thm:zero-free} applies. Although $\phi((1,0)^T)=0.6$ and $\phi((0,1)^T)=3/\sqrt{73}$, \eqref{mean} gives the common root factor $\rb=0.410624\ldots$. This includes the quadratic test in Section~\ref{sec:three} with $B$ replaced by $A$.

\subsection{The maximizing transient horizon}\label{app:transient-horizon}
For the family in Section~\ref{sec:transient}, let $(u_1,u_2)$ be the interval on which $f_S>\gamma$ in one period. The transient theorem and its proof give the following refinement.

Let $n_j^*$ be any maximizing index in the formula for $C_j(\gamma)$ in the proof of Theorem~\ref{thm:transient}. Then
\[
 \frac{n_j^*}{j}\longrightarrow 2(u_2-u_1)
 =2\arcsin\sqrt{\frac{a^2-\gamma^2}{a^2(1-\gamma^2)}}.
\]
Since $N_j/j\to\pi$, all subsequential limits $\tau$ lie in $[0,\pi]$. Zero is impossible by \eqref{cost} since $M_n\le1$. For $\tau>0$, \eqref{drift} gives $c(\gamma)=2\max_t\int_t^{t+\tau/2}\log(f_S(u)/\gamma)\dd u$. On an arc of at most one period this equals twice the integral of the positive part only if the arc covers exactly $(u_1,u_2)$ up to endpoints. Solving $f_S=\gamma$ gives the stated length. The profile in \eqref{drift} can rise again: at $\tau=3\pi/2$, centering the extra half period at the maximum of $f_S$ gives a value larger than at $\tau=\pi$.

\clearpage
\endgroup

\begin{thebibliography}{}

\bibitem[Akaike, 1959]{akaike}
Akaike, H. (1959).
\newblock On a successive transformation of probability distribution and its
  application to the analysis of the optimum gradient method.
\newblock {\em Ann. Inst. Statist. Math.}, 11:1--16.

\bibitem[Akian et~al., 2016]{agn}
Akian, M., Gaubert, S., and Nussbaum, R. (2016).
\newblock Uniqueness of the fixed point of nonexpansive semidifferentiable
  maps.
\newblock {\em Trans. Amer. Math. Soc.}, 368:1271--1320.

\bibitem[Bahlibi et~al., 2025]{bahlibi25}
Bahlibi, M.~T., Kar\'atson, J., and Korotov, S. (2025).
\newblock Discrete maximum principles with computable mesh conditions for
  nonlinear elliptic finite element problems.
\newblock {\em Appl. Numer. Math.}, 210:222--244.

\bibitem[Baker et~al., 2005]{bjm}
Baker, A.~H., Jessup, E.~R., and Manteuffel, T. (2005).
\newblock A technique for accelerating the convergence of restarted {GMRES}.
\newblock {\em SIAM J. Matrix Anal. Appl.}, 26:962--984.

\bibitem[Borda, 2024]{borda}
Borda, B. (2024).
\newblock On the distribution of {Sudler} products and {Birkhoff} sums for the
  irrational rotation.
\newblock {\em Ann. Inst. Fourier}, 74(5):2013--2075.

\bibitem[Brune et~al., 2015]{brune}
Brune, P.~R., Knepley, M.~G., Smith, B.~F., and Tu, X. (2015).
\newblock Composing scalable nonlinear algebraic solvers.
\newblock {\em SIAM Rev.}, 57(4):535--565.

\bibitem[Chang and Chern, 2003]{cc03}
Chang, Q. and Chern, I.-L. (2003).
\newblock Acceleration methods for total variation-based image denoising.
\newblock {\em SIAM J. Sci. Comput.}, 25(3):982--994.

\bibitem[Colbrook et~al., 2026]{cst}
Colbrook, M.~J., Stepaniants, G., and Townsend, A. (2026).
\newblock A complete resolution of {Forsythe}'s conjecture: Consequences for
  restarted {Krylov} methods and discrete dynamics.
\newblock preprint, arXiv:2609.04659v3.

\bibitem[{De Sterck}, 2012]{ds12}
{De Sterck}, H. (2012).
\newblock A nonlinear {GMRES} optimization algorithm for canonical tensor
  decomposition.
\newblock {\em SIAM J. Sci. Comput.}, 34(3):A1351--A1379.

\bibitem[{De Sterck}, 2013]{ds13}
{De Sterck}, H. (2013).
\newblock Steepest descent preconditioning for nonlinear {GMRES} optimization.
\newblock {\em Numer. Linear Algebra Appl.}, 20(3):453--471.

\bibitem[{De Sterck} and He, 2021]{dh}
{De Sterck}, H. and He, Y. (2021).
\newblock On the asymptotic linear convergence speed of {Anderson}
  acceleration, {Nesterov} acceleration, and nonlinear {GMRES}.
\newblock {\em SIAM J. Sci. Comput.}, 43:S21--S46.

\bibitem[{De Sterck} and He, 2022]{dh22}
{De Sterck}, H. and He, Y. (2022).
\newblock Linear asymptotic convergence of {Anderson} acceleration: Fixed-point
  analysis.
\newblock {\em SIAM J. Matrix Anal. Appl.}, 43(4):1755--1783.

\bibitem[{De Sterck} et~al., 2024]{dhk24}
{De Sterck}, H., He, Y., and Krzysik, O.~A. (2024).
\newblock {Anderson} acceleration as a {Krylov} method with application to
  convergence analysis.
\newblock {\em J. Sci. Comput.}, 99:12.

\bibitem[{De Sterck} and Howse, 2016]{dhow16}
{De Sterck}, H. and Howse, A. (2016).
\newblock Nonlinearly preconditioned optimization on {Grassmann} manifolds for
  computing approximate {Tucker} tensor decompositions.
\newblock {\em SIAM J. Sci. Comput.}, 38(2):A997--A1018.

\bibitem[Diening et~al., 2020]{dftw20}
Diening, L., Fornasier, M., Tomasi, R., and Wank, M. (2020).
\newblock A relaxed {Ka\v{c}anov} iteration for the $p$-{Poisson} problem.
\newblock {\em Numer. Math.}, 145:1--34.

\bibitem[Embree, 2003]{embree}
Embree, M. (2003).
\newblock The tortoise and the hare restart {GMRES}.
\newblock {\em SIAM Rev.}, 45(2):259--266.
\newblock doi:10.1137/S003614450139961.

\bibitem[Faber et~al., 2023]{flt}
Faber, V., Liesen, J., and Tich\'y, P. (2023).
\newblock On the {Forsythe} conjecture.
\newblock {\em BIT Numer. Math.}, 63:49.

\bibitem[Greif and He, 2026]{gh26}
Greif, C. and He, Y. (2026).
\newblock Convergence properties of nonlinear {GMRES} applied to linear
  systems.
\newblock {\em SIAM J. Matrix Anal. Appl.}, 47(1):330--352.

\bibitem[He, 2025]{helinear}
He, Y. (2025).
\newblock The worst-case root-convergence factor of {GMRES}(1).
\newblock preprint, arXiv:2501.10248.

\bibitem[He, 2026a]{he}
He, Y. (2026a).
\newblock Convergence analysis for nonlinear {GMRES}.
\newblock {\em IMA J. Numer. Anal.}
\newblock doi:10.1093/imanum/draf143.

\bibitem[He, 2026b]{healt}
He, Y. (2026b).
\newblock Convergence analysis of an alternating nonlinear {GMRES} on linear
  systems.
\newblock {\em Numer. Linear Algebra Appl.}, 33(1):e70065.

\bibitem[He, 2026c]{heprec}
He, Y. (2026c).
\newblock Properties of nonlinear {GMRES} applied to the preconditioned
  {Richardson} iteration.
\newblock preprint, arXiv:2603.25983.

\bibitem[He and Mang, 2026]{hm25}
He, Y. and Mang, A. (2026).
\newblock A generalized alternating {NGMRES} method for {PDE}-constrained
  optimization problems governed by transport equations.
\newblock {\em J. Numer. Math.}, 34:685--724.
\newblock doi:10.1515/jnma-2025-0174.

\bibitem[He and Rebholz, 2026a]{hr26}
He, Y. and Rebholz, L.~G. (2026a).
\newblock Convergence analysis and proof of acceleration for {NGMRES} applied
  to the {Picard} iteration for {Navier--Stokes} equations.
\newblock {\em SIAM J. Sci. Comput.}
\newblock to appear.

\bibitem[He and Rebholz, 2026b]{hr26b}
He, Y. and Rebholz, L.~G. (2026b).
\newblock On a blended {Anderson} / {NGMRES} acceleration for the
  {Navier--Stokes} {Picard} iteration: convergence analysis and adaptive depth
  selection.
\newblock preprint, arXiv:2605.17664v2.

\bibitem[He et~al., 2026]{hrx26}
He, Y., Rebholz, L.~G., and Xiao, M. (2026).
\newblock {NGMRES} convergence analysis and proof of acceleration for
  contractive and noncontractive iterations.
\newblock preprint, arXiv:2607.14268v2.

\bibitem[Huang et~al., 2022]{hdlz}
Huang, Y., Dai, Y.-H., Liu, X.-W., and Zhang, H. (2022).
\newblock On the asymptotic convergence and acceleration of gradient methods.
\newblock {\em J. Sci. Comput.}, 90:7.

\bibitem[Krzysik et~al., 2025]{kds25}
Krzysik, O.~A., {De Sterck}, H., and Smith, A. (2025).
\newblock Asymptotic convergence of restarted {Anderson} acceleration for
  certain normal linear systems.
\newblock {\em SIAM J. Sci. Comput.}
\newblock doi:10.1137/24M1672262.

\bibitem[Mallet-Paret and Nussbaum, 2002]{mpn}
Mallet-Paret, J. and Nussbaum, R.~D. (2002).
\newblock Eigenvalues for a class of homogeneous cone maps arising from
  max-plus operators.
\newblock {\em Discrete Contin. Dyn. Syst.}, 8:519--562.

\bibitem[Oosterlee and Washio, 2000]{ow00}
Oosterlee, C.~W. and Washio, T. (2000).
\newblock {Krylov} subspace acceleration of nonlinear multigrid with
  application to recirculating flows.
\newblock {\em SIAM J. Sci. Comput.}, 21(5):1670--1690.

\bibitem[Riseth, 2019]{riseth}
Riseth, A.~N. (2019).
\newblock Objective acceleration for unconstrained optimization.
\newblock {\em Numer. Linear Algebra Appl.}, 26(1):e2216.

\bibitem[Savage and Chen, 2005]{sc05}
Savage, J. and Chen, K. (2005).
\newblock An improved and accelerated non-linear multigrid method for
  total-variation denoising.
\newblock {\em Int. J. Comput. Math.}, 82(8):1001--1015.

\bibitem[Vecharynski and Langou, 2010]{vl08}
Vecharynski, E. and Langou, J. (2010).
\newblock The cycle-convergence of restarted {GMRES} for normal matrices is
  sublinear.
\newblock {\em SIAM J. Sci. Comput.}, 32(1):186--196.

\bibitem[Vecharynski and Langou, 2011]{vl09}
Vecharynski, E. and Langou, J. (2011).
\newblock Any admissible cycle-convergence behavior is possible for restarted
  {GMRES} at its initial cycles.
\newblock {\em Numer. Linear Algebra Appl.}, 18(3):499--511.

\bibitem[Washio and Oosterlee, 1997]{wo97}
Washio, T. and Oosterlee, C.~W. (1997).
\newblock {Krylov} subspace acceleration for nonlinear multigrid schemes.
\newblock {\em Electron. Trans. Numer. Anal.}, 6:271--290.

\bibitem[Zavorin et~al., 2003]{zoe}
Zavorin, I., O'Leary, D.~P., and Elman, H. (2003).
\newblock Complete stagnation of {GMRES}.
\newblock {\em Linear Algebra Appl.}, 367:165--183.
\newblock doi:10.1016/S0024-3795(02)00612-2.

\end{thebibliography}
\end{document}